\documentclass[11pt]{preprint}
\usepackage[full]{textcomp}
\usepackage[osf]{newtxtext} 
\usepackage{colortbl}
\usepackage{stmaryrd}
\usepackage{dsfont}
\usepackage{comment}
\usepackage[usenames,dvipsnames]{xcolor}

\newcommand{\argmin}{\mathrm{argmin}}
\newcommand{\argmax}{\mathrm{argmax}}

\usepackage{amssymb}
\usepackage{amsmath}
\usepackage{lmodern}
\usepackage{mathtools}

\usepackage{hyperref}
\usepackage{breakurl}
\usepackage{float}
\usepackage{aligned-overset}
\usepackage{mhenvs}
\usepackage{mhequ} 
\newcommand{\be}{\begin{equation*}}
\newcommand{\ee}{\end{equation*}}
\usepackage{mhsymb}
\usepackage{booktabs}
\usepackage{tikz,tkz-tab}
\tikzset{every picture/.style={line width=0.75pt}} 
\usetikzlibrary{matrix,decorations.pathreplacing, calc, positioning,fit,arrows.meta}

\usepackage{pgfplots}
\pgfplotsset{compat=1.18}
\usetikzlibrary{babel}

\usepackage{tcolorbox}
\usepackage{mathrsfs}
\usepackage[utf8]{inputenc}
\usepackage{longtable}
\usepackage{wrapfig}
\usepackage{subcaption}
\usepackage{mathrsfs}
\usepackage{epsfig}
\usepackage{microtype}
\usepackage{comment}
\usepackage{wasysym}
\usepackage{centernot}
\usepackage{enumitem}
\usepackage{bm}
\usepackage{stackrel}
\usepackage{graphicx}
\makeatletter
\newcommand{\globalcolor}[1]{%
  \color{#1}\global\let\default@color\current@color
}
\makeatother

\usetikzlibrary{calc}
\usetikzlibrary{decorations}
\usetikzlibrary{positioning}
\usetikzlibrary{shapes}
\usetikzlibrary{external}

\definecolor{blush}{rgb}{0.87, 0.36, 0.51}
	\definecolor{brightcerulean}{rgb}{0.11, 0.67, 0.84}
	\definecolor{greenryb}{rgb}{0.4, 0.69, 0.2}

\newif\ifdark
\darkfalse

\ifdark
\definecolor{darkred}{rgb}{0.9,0.2,0.2}
\definecolor{darkblue}{rgb}{0.7,0.3,1}
\definecolor{darkgreen}{rgb}{0.1,0.9,0.1}
\definecolor{franck}{rgb}{0,0.8,1}
\definecolor{pagebackground}{rgb}{.15,.21,.18}
\definecolor{pageforeground}{rgb}{.84,.84,.85}
\pagecolor{pagebackground}
\AtBeginDocument{\globalcolor{pageforeground}}
\definecolor{symbols}{rgb}{0,0.7,1}
\colorlet{connection}{red!80!black}
\colorlet{boxcolor}{blue!50}

\else

\definecolor{darkred}{rgb}{0.7,0.1,0.1}
\definecolor{darkblue}{rgb}{0.4,0.1,0.8}
\definecolor{darkgreen}{rgb}{0.1,0.7,0.1}
\definecolor{franck}{rgb}{0,0,1}
\definecolor{pagebackground}{rgb}{1,1,1}
\definecolor{pageforeground}{rgb}{0,0,0}
\colorlet{symbols}{blue!90!black}
\colorlet{connection}{red!30!black}
\colorlet{boxcolor}{blue!50!black}

\fi

\def\slash{\leavevmode\unskip\kern0.18em/\penalty\exhyphenpenalty\kern0.18em}
\def\dash{\leavevmode\unskip\kern0.18em--\penalty\exhyphenpenalty\kern0.18em}

\DeclareMathAlphabet{\mathbbm}{U}{bbm}{m}{n}

\DeclareFontFamily{U}{BOONDOX-calo}{\skewchar\font=45 }
\DeclareFontShape{U}{BOONDOX-calo}{m}{n}{
  <-> s*[1.05] BOONDOX-r-calo}{}
\DeclareFontShape{U}{BOONDOX-calo}{b}{n}{
  <-> s*[1.05] BOONDOX-b-calo}{}
\DeclareMathAlphabet{\mcb}{U}{BOONDOX-calo}{m}{n}
\SetMathAlphabet{\mcb}{bold}{U}{BOONDOX-calo}{b}{n}

\setlist{noitemsep,topsep=4pt,leftmargin=1.5em}

\DeclareMathAlphabet{\mathbbm}{U}{bbm}{m}{n}

\DeclareMathAlphabet{\mcb}{U}{BOONDOX-calo}{m}{n}
\SetMathAlphabet{\mcb}{bold}{U}{BOONDOX-calo}{b}{n}
\DeclareFontFamily{U}{mathx}{\hyphenchar\font45}
\DeclareFontShape{U}{mathx}{m}{n}{
      <5> <6> <7> <8> <9> <10>
      <10.95> <12> <14.4> <17.28> <20.74> <24.88>
      mathx10
      }{}
\DeclareSymbolFont{mathx}{U}{mathx}{m}{n}
\DeclareMathSymbol{\bigtimes}{1}{mathx}{"91}

\def\s{\mathfrak{s}}

\def\emptyset{{\centernot\ocircle}}

\providecommand{\figures}{false}
{ \ifthenelse{\equal{\figures}{false}} {#1}{$$ {\rm Figure \ missing !} $$} }{}

\newcommand{\dd}{\,\mathrm{d}}

\usepackage{mathtools}

\tikzstyle{tinydots}=[dash pattern=on \pgflinewidth off \pgflinewidth]
\tikzstyle{superdense}=[dash pattern=on 4pt off 1pt]

\newcommand{\beq}{\begin{equation}}
\newcommand{\eeq}{\end{equation}}

\usepackage{empheq}

\def\${|\!|\!|}

\newcounter{theorem}

\newtheorem{ex}[theorem]{Example}

\newenvironment{DIFnomarkup}{}{} 

\theorembodyfont{\rmfamily}

\newfont{\indic}{bbmss12}

\def\Nabla_#1{\nabla_{\!#1}}

\makeatletter
\pgfdeclareshape{crosscircle}
{
  \inheritsavedanchors[from=circle] 
  \inheritanchorborder[from=circle]
  \inheritanchor[from=circle]{north}
  \inheritanchor[from=circle]{north west}
  \inheritanchor[from=circle]{north east}
  \inheritanchor[from=circle]{center}
  \inheritanchor[from=circle]{west}
  \inheritanchor[from=circle]{east}
  \inheritanchor[from=circle]{mid}
  \inheritanchor[from=circle]{mid west}
  \inheritanchor[from=circle]{mid east}
  \inheritanchor[from=circle]{base}
  \inheritanchor[from=circle]{base west}
  \inheritanchor[from=circle]{base east}
  \inheritanchor[from=circle]{south}
  \inheritanchor[from=circle]{south west}
  \inheritanchor[from=circle]{south east}
  \inheritbackgroundpath[from=circle]
  \foregroundpath{
    \centerpoint%
    \pgf@xc=\pgf@x%
    \pgf@yc=\pgf@y%
    \pgfutil@tempdima=\radius%
    \pgfmathsetlength{\pgf@xb}{\pgfkeysvalueof{/pgf/outer xsep}}%
    \pgfmathsetlength{\pgf@yb}{\pgfkeysvalueof{/pgf/outer ysep}}%
    \ifdim\pgf@xb<\pgf@yb%
      \advance\pgfutil@tempdima by-\pgf@yb%
    \else%
      \advance\pgfutil@tempdima by-\pgf@xb%
    \fi%
    \pgfpathmoveto{\pgfpointadd{\pgfqpoint{\pgf@xc}{\pgf@yc}}{\pgfqpoint{-0.707107\pgfutil@tempdima}{-0.707107\pgfutil@tempdima}}}
    \pgfpathlineto{\pgfpointadd{\pgfqpoint{\pgf@xc}{\pgf@yc}}{\pgfqpoint{0.707107\pgfutil@tempdima}{0.707107\pgfutil@tempdima}}}
    \pgfpathmoveto{\pgfpointadd{\pgfqpoint{\pgf@xc}{\pgf@yc}}{\pgfqpoint{-0.707107\pgfutil@tempdima}{0.707107\pgfutil@tempdima}}}
    \pgfpathlineto{\pgfpointadd{\pgfqpoint{\pgf@xc}{\pgf@yc}}{\pgfqpoint{0.707107\pgfutil@tempdima}{-0.707107\pgfutil@tempdima}}}
  }
}
\makeatother

\def\symbol#1{\textcolor{symbols}{#1}}

\def\decorate#1#2{
        \ifnum#2>0
    		\foreach \count in {1,...,#2}{
	       	let
				\p1 = (sourcenode.center),
                \p2 = (sourcenode.east),
				\n1 = {\x2-\x1},
				\n2 = {1mm},
				\n3 = {(1.3+0.6*(\count-1))*\n1},
				\n4 = {0.7*\n1}
			in 
        		node[rectangle,fill=symbols,rotate=30,inner sep=0pt,minimum width=0.2*\n2,minimum height=\n2] at ($(sourcenode.center) + (\n3,\n4)$) {}
				}
		\fi
        \ifnum#1>0
    		\foreach \count in {1,...,#1}{
	       	let
				\p1 = (sourcenode.center),
                \p2 = (sourcenode.east),
				\n1 = {\x2-\x1},
				\n2 = {1mm},
				\n3 = {(1.3+0.6*(\count-1))*\n1},
				\n4 = {0.7*\n1}
			in 
        		node[rectangle,fill=symbols,rotate=-30,inner sep=0pt,minimum width=0.2*\n2,minimum height=\n2] at ($(sourcenode.center) + (-\n3,\n4)$) {}
				}
		\fi
}

\tikzset{
    dectriangle/.style 2 args={
        triangle,
        alias=sourcenode,
        append after command={\decorate{#1}{#2}}
    },
    dectriangle/.default={0}{0},
}

\tikzset{
	cross/.style={path picture={ 
  		\draw[symbols]
			(path picture bounding box.south east) -- (path picture bounding box.north west) (path picture bounding box.south west) -- (path picture bounding box.north east);
		}},
root/.style={circle,fill=green!50!black,inner sep=0pt, minimum size=1.2mm},
        dot/.style={circle,fill=pageforeground,inner sep=0pt, minimum size=1mm},
        dotred/.style={circle,fill=pageforeground!50!pagebackground,inner sep=0pt, minimum size=2mm},
        var/.style={circle,fill=pageforeground!10!pagebackground,draw=pageforeground,inner sep=0pt, minimum size=3mm},
        kernel/.style={semithick,shorten >=2pt,shorten <=2pt},
        kernels/.style={snake=zigzag,shorten >=2pt,shorten <=2pt,segment amplitude=1pt,segment length=4pt,line before snake=2pt,line after snake=5pt,},
        rho/.style={densely dashed,semithick,shorten >=2pt,shorten <=2pt},
           testfcn/.style={dotted,semithick,shorten >=2pt,shorten <=2pt},
        renorm/.style={shape=circle,fill=pagebackground,inner sep=1pt},
        labl/.style={shape=rectangle,fill=pagebackground,inner sep=1pt},
        xic/.style={very thin,circle,draw=symbols,fill=symbols,inner sep=0pt,minimum size=1.2mm},
        g/.style={very thin,rectangle,draw=symbols,fill=symbols!10!pagebackground,inner sep=0pt,minimum width=2.5mm,minimum height=1.2mm},
        xi/.style={very thin,circle,draw=symbols,fill=symbols!10!pagebackground,inner sep=0pt,minimum size=1.2mm},
	xies/.style={very thin,rectangle,fill=green!50!black!25,draw=symbols,inner sep=0pt,minimum size=1.1mm},
	xiesf/.style={very thin,rectangle,fill=green!50!black,draw=symbols,inner sep=0pt,minimum size=1.1mm},
        xix/.style={very thin,crosscircle,fill=symbols!10!pagebackground,draw=symbols,inner sep=0pt,minimum size=1.2mm},
        X/.style={very thin,cross,rectangle,fill=pagebackground,draw=symbols,inner sep=0pt,minimum size=1.2mm},
	xib/.style={thin,circle,fill=symbols!10!pagebackground,draw=symbols,inner sep=0pt,minimum size=1.6mm},
	xie/.style={thin,circle,fill=green!50!black,draw=symbols,inner sep=0pt,minimum size=1.6mm},
	xid/.style={thin,circle,fill=symbols,draw=symbols,inner sep=0pt,minimum size=1.6mm},
	xibx/.style={thin,crosscircle,fill=symbols!10!pagebackground,draw=symbols,inner sep=0pt,minimum size=1.6mm},
	kernels2/.style={very thick,draw=connection,segment length=12pt},
	keps/.style={thin,draw=symbols,->},
	kepspr/.style={thick,draw=connection,->},
	krho/.style={thin,draw=symbols,superdense,->},
	krhopr/.style={thick,draw=connection,superdense},
	triangle/.style = { regular polygon, regular polygon sides=3},
	not/.style={thin,circle,draw=connection,fill=connection,inner sep=0pt,minimum size=0.5mm},
	diff/.style = {very thin,draw=symbols,triangle,fill=red!50!black,inner sep=0pt,minimum size=1.6mm},
	diff1/.style = {very thin,dectriangle={1}{0},fill=red!50!black,draw=symbols,inner sep=0pt,minimum size=1.6mm},
	diff2/.style = {very thin,dectriangle={1}{1},fill=red!50!black,draw=symbols,inner sep=0pt,minimum size=1.6mm},
		diffmini/.style = {very thin,rectangle,fill=black,draw=black,inner sep=0pt,minimum size=0.75mm},
	 kernelsmod/.style={very thick,draw=connection,segment length=12pt},
	 rec/.style = {very thin,rectangle,fill=black,draw=black,inner sep=0pt,minimum size=2mm},
	cerc/.style={very thin,circle,draw=black,fill=symbols,inner sep=0pt,minimum size=2mm},
	stars/.style={very thin,star,star points=6,star point ratio=0.5, draw=black,fill=red,inner sep=0pt,minimum size=0.7mm},
	>=stealth,
        }
        \tikzset{
root/.style={circle,fill=black!50,inner sep=0pt, minimum size=3mm},
        circ/.style={circle,fill=white,draw=black,very thin,inner sep=.5pt, minimum size=1.2mm},
        round1/.style={fill=white,outer sep = 0,inner sep=2pt,rounded corners=1mm,draw,text=black,thin,minimum size=1.2mm},
          circ1/.style={circle,fill=red!10,draw=red,very thin,inner sep=.5pt, minimum size=1.2mm},
        rect/.style={fill=white,outer sep = 0,inner sep=2pt,rectangle,draw,text=black,thin,minimum size=1.2mm},
        rect1/.style={fill=white,outer sep = 0,inner sep=2pt,rectangle,draw,text=black,thin,minimum size=1.2mm},
        round2/.style={fill=red!10,outer sep = 0,inner sep=2pt,rounded corners=1mm,draw,text=black,thin,minimum size=1.2mm},
       round3/.style={fill=blue!10,outer sep = 0,inner sep=2pt,rounded corners=1mm,draw,text=black,thin,minimum size=1.2mm}, 
        rect2/.style={fill=black!10,outer sep = 0,inner sep=2pt,rectangle,draw,text=black,thin,minimum size=1.2mm},
        dot/.style={circle,fill=black,inner sep=0pt, minimum size=1.2mm},
        dotred/.style={circle,fill=black!50,inner sep=0pt, minimum size=2mm},
        var/.style={circle,fill=black!10,draw=black,inner sep=0pt, minimum size=3mm},
        kernel/.style={semithick,shorten >=2pt,shorten <=2pt},
         diag/.style={thin,shorten >=4pt,shorten <=4pt},
        kernel1/.style={thick},
        kernels/.style={snake=zigzag,shorten >=2pt,shorten <=2pt,segment amplitude=1pt,segment length=4pt,line before snake=2pt,line after snake=5pt,},
		kernels1/.style={snake=zigzag,segment amplitude=0.5pt,segment length=2pt},
		rho1/.style={densely dotted,semithick},
        rho/.style={densely dashed,semithick,shorten >=2pt,shorten <=2pt},
           testfcn/.style={dotted,semithick,shorten >=2pt,shorten <=2pt},
           visible/.style={draw, circle, fill, inner sep=0.25ex},
        renorm/.style={shape=circle,fill=white,inner sep=1pt},
        labl/.style={shape=rectangle,fill=white,inner sep=1pt},
        xic/.style={very thin,circle,fill=symbols,draw=black,inner sep=0pt,minimum size=1.2mm},
        xi/.style={very thin,circle,fill=blue!10,draw=black,inner sep=0pt,minimum size=1.2mm},
	xib/.style={very thin,circle,fill=blue!10,draw=black,inner sep=0pt,minimum size=1.6mm},
	xie/.style={very thin,circle,fill=green!50!black,draw=black,inner sep=0pt,minimum size=1mm},
	xid/.style={very thin,circle,fill=symbols,draw=black,inner sep=0pt,minimum size=1.6mm},
	edgetype/.style={very thin,circle,draw=black,inner sep=0pt,minimum size=5mm},
	nodetype/.style={very thick,circle,draw=black,inner sep=0pt,minimum size=5mm},
	kernels2/.style={very thick,draw=connection,segment length=12pt},
clean/.style={thin,circle,fill=black,inner sep=0pt,minimum size=1mm},	not/.style={thin,circle,fill=symbols,draw=connection,fill=connection,inner sep=0pt,minimum size=0.8mm},
	>=stealth,
        }

\makeatletter
\def\DeclareSymbol#1#2#3{%
	\expandafter\gdef\csname MH@symb@#1\endcsname{\tikzsetnextfilename{symbol#1}%
	\tikz[baseline=#2,scale=0.15,draw=symbols,line join=round]{#3}}%
	\expandafter\gdef\csname MH@symb@#1s\endcsname{\scalebox{0.75}{\tikzsetnextfilename{symbol#1}%
	\tikz[baseline=#2,scale=0.15,draw=symbols,line join=round]{#3}}}%
	\expandafter\gdef\csname MH@symb@#1ss\endcsname{\scalebox{0.65}{\tikzsetnextfilename{symbol#1}%
	\tikz[baseline=#2,scale=0.15,draw=symbols,line join=round]{#3}}}%
	}
\def\<#1>{\ifthenelse{\boolean{mmode}}{\mathchoice{\csname MH@symb@#1\endcsname}{\csname MH@symb@#1\endcsname}{\csname MH@symb@#1s\endcsname}{\csname MH@symb@#1ss\endcsname}}{\csname MH@symb@#1\endcsname}}
\makeatother

 \def\1{\mathbf{\symbol{1}}}

\DeclareMathAlphabet{\mathpzc}{OT1}{pzc}{m}{it}

\def\eqref#1{(\ref{#1})}

\makeatletter 
\newcommand*{\bigcdot}{}
\DeclareRobustCommand*{\bigcdot}{%
  \mathbin{\mathpalette\bigcdot@{}}%
}
\newcommand*{\bigcdot@scalefactor}{.5}
\newcommand*{\bigcdot@widthfactor}{1.15}
\newcommand*{\bigcdot@}[2]{%
  \sbox0{$#1\vcenter{}$}
  \sbox2{$#1\cdot\m@th$}%
  \hbox to \bigcdot@widthfactor\wd2{%
    \hfil
    \raise\ht0\hbox{%
      \scalebox{\bigcdot@scalefactor}{%
        \lower\ht0\hbox{$#1\bullet\m@th$}%
      }%
    }%
    \hfil
  }%
}
\makeatother

\def\act{\bigcdot}

\tcbset
{colframe=boxcolor,colback=symbols!7!pagebackground,coltext=pageforeground,
fonttitle=\bfseries,nobeforeafter,center title,size=fbox,boxsep=1.5pt,
top=0mm,bottom=0mm,boxsep=0mm,tcbox raise base}

\def\two{{\<generic>\kern0.05em\<genericb>}}
\def\twoI{{\<Ito>\kern0.05em\<Itob>}}

\def\mail#1{\burlalt{#1}{mailto:#1}}

\usepackage{thmtools}

\declaretheorem[style=definition]{example}

\definecolor{greenline}{RGB}{60,130,80}
\definecolor{blueconn}{RGB}{0,90,255}
\definecolor{rednote}{RGB}{220,50,47}

\tikzset{
cutatom/.style={
circle,
draw=rednote,
fill=white,
very thick,
minimum size=7pt,
inner sep=0pt
},
atom/.style={
circle,
draw=black,
fill=white,
thick,
minimum size=7pt,
inner sep=0pt
}
}
\begin{document}

\title{A new perspective on the Erd\H{o}s-Salmhofer-Yau algorithm}

\author{Yvain Bruned, Valentin Clarisse}
\institute{ 
	Université de Lorraine, CNRS, IECL, F-54000 Nancy, France
	\\
	Email:\ \begin{minipage}[t]{\linewidth}
		\mail{yvain.bruned@univ-lorraine.fr}
		\\
		\mail{valentin.clarisse@univ-lorraine.fr}.
\end{minipage}}

\maketitle 

\begin{abstract}
We introduce a new graph formulation of the algorithm developed by Erd\H{o}s, Salmhofer and Yau, that they used to estimate diagrams in the derivation of a quantum diffusion kinetic equation. Our approach relies on a representation of Erd\H{o}s, Salmhofer and Yau tower matrices by oriented bicolour graphs, in which the notions of pivots and covered indices can be naturally interpreted in terms of edge length and fundamental cycles. This representation allows us to rephrase the Erd\H{o}s, Salmhofer and Yau algorithm as a cutting algorithm, and to characterise the two patterns behind power gains in the estimates. By bounding from below the number of occurrences of these two configurations, we recover the Erd\H{o}s, Salmhofer and Yau estimate. This new perspective is a step in a unified understanding of reduction algorithms in the context of derivations of kinetic equations.
\end{abstract}

\setcounter{tocdepth}{2}
\tableofcontents
\section{Introduction}
The rigorous derivation of diffusive equations and wave kinetic equations based on microscopic dynamics aims at understanding how macroscopic irreversible dynamics can emerge from microscopic reversible ones. This question, which is a part of the sixth Hilbert problem, occurs in various contexts, like hard sphere dynamics \cite{L75,BGS16,BGSS23,DHM25,DHM25b}, wave turbulence \cite{BGHS21,DH21,DH23,DH26a,DH23b}, and quantum random diffusion \cite{ESY07,ESY08,H24}.

In all these models, the main difficulty is to control perturbative expansions whose combinatorial complexity explodes with the order of the expansion. The terms of this expansion can be indexed by graphs. A major goal is to identify the leading graphs and show that the others are sufficiently negligible to compensate for their overgrowth. The use of tree-like structures to organise and control perturbative expansions also appears in quantum field theory, see the work of Rivasseau \cite{R91} and the work of Rivasseau and Wang \cite{RW14} about resummation of Feynman diagrams.

In the context of the random Schrödinger equation, Erdős, Salmhofer and Yau showed in \cite{ESY07}, \cite{ESY08} the weak convergence of the Wigner distribution towards the solution of a diffusive equation, in the scaling $t\sim\lambda^{-2-\kappa}$ where $\lambda$ is a coupling constant and $\kappa>0$ is a small fixed constant. A major ingredient of their proof is an estimate of the diagrams without recollision, indexed by permutations $\sigma\in\mathfrak{S}_k$. Each permutation is associated with a matrix $M(\sigma)$ which encodes the constraints between the momenta appearing in the propagators. They establish the following key estimate
$$
E(M(\sigma))\lesssim\lambda^{c\deg(\sigma)}\lvert\log(\eta)\rvert^2
$$
for a constant $c>0$, and where $\deg(\sigma)$ is a measure of the complexity of $\sigma$, and $E(M(\sigma))$ is an integral expression which, up to a multiplicative factor, multiplies the truncated amplitude of the no-recollision diagram associated with the permutation $\sigma$ (\ref{eq:E}). All the precise definitions of these terms are recalled below. To show this estimate, Erdős, Salmhofer and Yau introduce an algorithm of successive integrations, based on a classification of the permutation indices in different categories: peaks, valleys, ladders and slopes. Each category determines some integration and the associated analytic cost. The order of the operations is prescribed by the row order of $M(\sigma)$.

In their work \cite{LS11}, Lukkarinen and Spohn also develop procedures of graph reduction in which the choice of the integrated momenta has a strong link with the structure of the associated graph. These techniques have been widely developed in the derivation of the wave kinetic equation for the non-linear Schrödinger equation \cite{BGHS21,DH21,DH23,DH26a,DH23b,DH26b}. More recently, such methods have been used in the framework of unidimensional systems, notably by Vassilev \cite{V25} for the Majda–McLaughlin–Tabak model and by Vassilev and Wu \cite{VW26} for the $\beta$-FPUT system.

Similar combinatorial difficulties arise in the
derivation of the Boltzmann equation from the hard-sphere dynamics. Various methods have been developed to
control the complexity of the expansions, notably
collision tree pruning procedures \cite{BGS16}
and cluster expansions \cite{BGSS22,BGSS23}.
More recently, Deng, Hani, and Ma \cite{DHM25} introduced
a molecule reduction algorithm that enables the
derivation of the Boltzmann equation over long time scales.
This work subsequently led to the derivation of
hydrodynamic equations from the hard-sphere dynamics \cite{DHM25b}.

In \cite{BC26a}, \cite{BC26b}, we proposed an interpretation of the algorithms used in \cite{DH23} and \cite{DHM25} as Kruskal-type algorithms \cite{K56}. The choice of the cutting sequence is led by cycle detection.
The notion of spanning tree has also been developed by Hernández in \cite{H24} to solve another quantum diffusion problem. Starting from a representation of Schrödinger evolution in terms of trajectories, Hernández builds geometric skeletons by extracting minimum spanning forests of graphs associated to the trajectories, using a Kruskal algorithm. More recently, Black, Drogin and Hernández in \cite{BDH25a}, \cite{BDH25b} developed methods from random matrix theory in order to study quantum random diffusion without using the usual graph expansions.

The aim of the present article is to give a new perspective on the Erdős, Salmhofer and Yau algorithm, by introducing a new diagrammatic representation of tower matrices, in terms of oriented bicolour (say, black and blue) graphs. In this setting, the black edges correspond to the rows of the matrix, and the blue edges correspond to the columns of the matrix. The choice of an integration momentum consists in identifying a blue edge whose right vertex coincides with the vertex currently processed by the algorithm. Proposition \ref{prop5.5} gives a graphical characterisation of pivot columns in terms of blue edge lengths, then Proposition \ref{prop5.7} provides an interpretation of the notion of covering using fundamental cycles. The bicolour graph representation allows us to reformulate all the steps of the algorithm in terms of graph configurations, which constitutes Proposition \ref{prop5.8}. The previous three propositions give a link between Erd\H{o}s, Salmhofer and Yau combinatorial objects and the new bicolour graph representation.

We finally show in Theorem \ref{thm5.9} that there are two non-terminal steps responsible for the analytic gain.

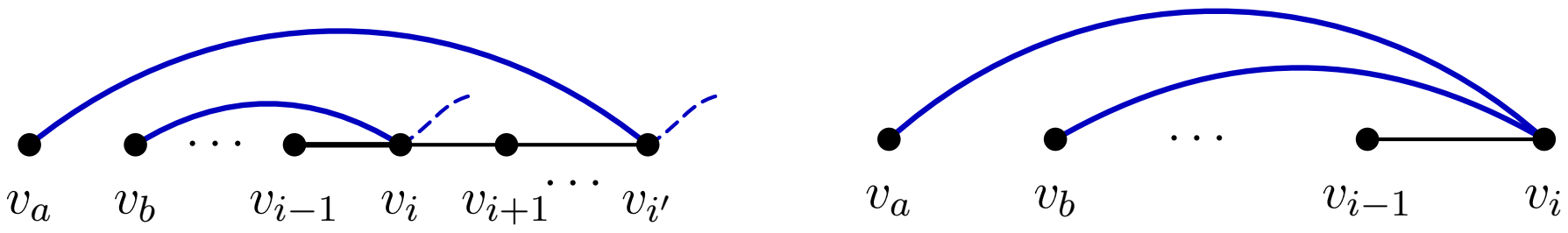
\begin{minipage}{\linewidth}
\centering

\begin{minipage}[t]{0.49\linewidth}
\centering
\pgfmathsetlengthmacro{\ESYx}{\linewidth/9.3}
\pgfmathsetlengthmacro{\ESYy}{\linewidth/8.5}

\begin{tikzpicture}[
    x=\ESYx,
    y=\ESYy,
    line cap=round,
    line join=round
]
\coordinate (Va)  at (0,0);
\coordinate (Vb)  at (1.2,0);
\coordinate (Vhm) at (3,0);
\coordinate (Vh)  at (4.2,0);
\coordinate (Vhp) at (5.4,0);
\coordinate (VhP) at (7,0);

\draw[black,thick]
    (Vhm)--(Vh)--(Vhp)--(VhP);

\node at (2.15,0) {$\cdots$};
\node[below=2pt] at (6.2,0) {$\cdots$};

\draw[black,very thick]
    (Vhm)--(Vh);

\draw[blue!75!black,very thick]
    (Vb) to[bend left=32] (Vh);

\draw[blue!75!black,very thick]
    (Va) to[bend left=39] (VhP);

\draw[blue!75!black,thick,densely dashed]
    (Vh) to[out=28,in=190] ++(0.85,0.52);

\draw[blue!75!black,thick,densely dashed]
    (VhP) to[out=28,in=190] ++(0.85,0.52);

\foreach \P in {Va,Vb,Vhm,Vh,Vhp,VhP}{
    \fill[black] (\P) circle (2.5pt);
}
\node[below=6pt] at (Va) {$v_a$};
\node[below=6pt] at (Vb) {$v_b$};
\node[below=6pt] at (Vhm) {$v_{i-1}$};
\node[below=6pt] at (Vh) {$v_i$};
\node[below=6pt] at (Vhp) {$v_{i+1}$};
\node[below=6pt] at (VhP) {$v_{i'}$};

\path[use as bounding box]
    (-0.4,-0.9) rectangle (8.1,2.7);

\end{tikzpicture}
\end{minipage}
\hfill
\begin{minipage}[t]{0.49\linewidth}
\centering
\pgfmathsetlengthmacro{\ESYx}{\linewidth/7.9}
\pgfmathsetlengthmacro{\ESYy}{\linewidth/7.2}
\begin{tikzpicture}[
    x=\ESYx,
    y=\ESYy,
    line cap=round,
    line join=round
]
\coordinate (Va)  at (0,0);
\coordinate (Vb)  at (1.6,0);
\coordinate (Vhm) at (4.6,0);
\coordinate (Vh)  at (6.3,0);
\node at (3,0) {$\cdots$};

\draw[black,thick]
    (Vhm)--(Vh);
\draw[blue!75!black,very thick]
    (Va) to[bend left=42] (Vh);
\draw[blue!75!black,very thick]
    (Vb) to[bend left=30] (Vh);
\foreach \P in {Va,Vb,Vhm,Vh}{
    \fill[black] (\P) circle (2.5pt);
}
\node[below=6pt] at (Va) {$v_a$};
\node[below=6pt] at (Vb) {$v_b$};
\node[below=6pt] at (Vhm) {$v_{i-1}$};
\node[below=6pt] at (Vh) {$v_i$};

\path[use as bounding box]
    (-0.4,-0.9) rectangle (6.8,2.7);
\end{tikzpicture}
\end{minipage}
\end{minipage}

\medskip

These configurations can be naturally interpreted in terms of cycles in the bicolour graph.
Contrary to the Kruskal-type algorithms studied in \cite{BC26a}, \cite{BC26b}, the order of the processed vertices is a priori fixed: the algorithm is then non-greedy.

\medskip

Let us outline the paper by summarising the content of its sections. In Section \ref{sec:2framework}, we start by recalling the main results obtained by Erdős, Salmhofer and Yau (see Theorems \ref{thm_1}, \ref{thm_2} and \ref{thm_3}). We introduce the framework used through Definition \ref{tower_matrix} for the  tower matrices and the list of the analytic estimates involved in their algorithm (see \eqref{eq:E1},\eqref{eq:E2},\eqref{eq:E3}, \eqref{eq:E4},\eqref{eq:E5},\eqref{eq:E6},\eqref{eq:E7},\eqref{eq:E8}). In Section \ref{sec:3example}, we develop a complete example in a ``naive" way, to illustrate the choice of the order of integrated momenta. In Section \ref{sec:4pivot}, we recall the notions of peak, valley, ladder and slope in Definition \ref{def_peak_valley}. Then, the notion of pivot is introduced in Proposition \ref{prop4.2} and a key estimate is proved. The definitions and proof presented in Section \ref{sec:4pivot} are taken from \cite{ESY08}. Finally, in Section \ref{sec:5new}, we introduce a new representation of tower matrices using bicolour graphs, and we compare it with the Erdős, Salmhofer and Yau framework through Propositions \ref{prop5.4}, \ref{prop5.5}, \ref{prop5.7} and \ref{prop5.8}. We rephrase in a self-contained way the algorithm in this framework, characterise the patterns responsible for the analytical gains, and recover the estimate by Erdős, Salmhofer, and Yau. This constitutes the main theorem of this article (see Theorem \ref{thm5.9}). We illustrate this new formulation using the example from Section \ref{sec:3example}.

\subsection*{Acknowledgements} 
{\small
 Y. B. and V. C. gratefully acknowledge funding support from the European Research Council (ERC) through the ERC Starting Grant Low Regularity Dynamics via Decorated Trees (LoRDeT), grant agreement No.\ 101075208. Views and opinions expressed are however those of the author(s) only and do not necessarily reflect those of the European Union or the European Research Council. Neither the European Union nor the granting authority can be held responsible for them. }

\section{Framework, estimates and the rigidity theorem}
\label{sec:2framework}
We consider the following Schrödinger equation on $\mathbb{R}^d$ with $d\geqslant 3$:
$$
\begin{cases}
i\partial_t\psi=H\psi\\
\psi(0,\cdot)=\psi_0
\end{cases}
$$
where $\psi_0\in L^2(\mathbb{R}^d)$ is normalised ($\lVert\psi_0\rVert_2=1$) and $H=-\dfrac{1}{2}\Delta+\lambda V$, with $\lambda\in\mathbb{R}^*_+$ and $V$ an Anderson-Poisson-type random potential
$$
\forall x\in\mathbb{R}^d, \quad V(x)=\sum_{\gamma=1}^{+\infty} v_\gamma B(x-y_\gamma)
$$
where $(y_\gamma)_{\gamma\in\mathbb{N}^*}$ denotes a homogeneous Poisson process, the $v_\gamma$ are independent random variables and $B$ is a smooth, rapidly decreasing function.
Let us denote by $W_\psi$ the Wigner transform of $\psi\in L^2(\mathbb{R}^d)$, defined by
$$
\forall (x,p)\in\mathbb{R}^d\times\mathbb{R}^d, \quad W_\psi(x,p)=\int_{\mathbb{R}^d}e^{2\pi ip\cdot y}\overline{\psi\left(x+\dfrac{y}{2}\right)}\psi\left(x-\dfrac{y}{2}\right) \dd y
$$
and let us define its macroscopic version
$$
\forall (X,p)\in\mathbb{R}^d\times\mathbb{R}^d, \quad W_\psi^\varepsilon(X,p)=\dfrac{1}{\varepsilon^d}W_\psi\left(\dfrac{X}{\varepsilon},p\right).
$$
where $\varepsilon=\lambda^{\frac{\kappa}{2}+2}$.
In \cite{ESY08}, \cite{ESY07}, the authors show the following theorem.
\begin{theorem}[Erdős-Salmhofer-Yau]
	\label{thm_1}
For $\kappa>0$ sufficiently small, the expectation of the macroscopic Wigner distribution of the solution to the above random Schrödinger equation converges weakly to the solution $f$ of a heat equation as $\lambda$ goes to $0$
$$
\begin{cases}
\partial_Tf(T,X,e)=D_e\Delta_Xf(T,X,e)\\
\displaystyle f(0,X,e)=\delta_0(X)\int_{\mathbb{R}^d}\left\lvert\widehat{\psi_0}(p)\right\rvert^2\delta\left(e-\dfrac{\lvert p\rvert^2}{2}\right)\dd p
\end{cases},
$$
where $D_e=\dfrac{2e}{d(2\pi)^2\nu_e}$ with
$$\displaystyle\nu_e=2\pi\int_{\left\{v\in\mathbb{R}^d,\lvert v\rvert^2=2e\right\}}
\left\lvert\widehat B(v-v_0)\right\rvert^2
\left(1-\dfrac{v_0\cdot v}{2e}\right)
\dfrac{\dd S}{\sqrt{2e}}$$
The quantity $\nu_e$ does not depend on $v_0\in\mathbb{R}^d$ as $B$ is radial. More precisely, for every Schwartz function $O$ on $\mathbb{R}^d\times\mathbb{R}^d$, locally uniformly in time $T$
$$
\begin{aligned}
 &\lim_{\lambda\to 0}\int_{\mathbb{R}^d \times \mathbb{R}^d} O(X,v)\mathbf{E}\left[W^{\varepsilon}_{\psi(\lambda^{-2-\kappa}T)}(X,v)\right]
 \dd v \dd X\\=&\int_{\mathbb{R}^d \times \mathbb{R}^d} O(X,v)f\left(T,X,\dfrac{\lvert v\rvert^2}{2}\right) \dd v \dd X.
\end{aligned}
$$
\end{theorem}
Until the end of the article, we set $(t,x)=(\lambda^{-2-\kappa}T,\lambda^{-2-\frac{\kappa}{2}}X)$.
In \cite{ESY08},\cite{ESY07}, the authors introduce a renormalised dispersion $$\omega(p)=\dfrac{\lvert p\rvert^2}{2}+\lambda^2\theta(p)$$ where $\theta:\mathbb{R}^d\to\mathbb{C}$ is the self-energy (see \cite[Section 3.1]{ESY08}). We can split the Hamiltonian
$$
H=H_0+\widetilde{V}
$$
where $\widehat{H_0\psi}=\omega\widehat{\psi}$ is the free Hamiltonian of dispersion $\omega$ and $\widetilde{V}=\lambda V-\lambda^2\theta(-i\nabla)$ is the normalised potential. The Duhamel expansion can then be written:
$$
\psi(t)=\sum_{n=0}^{N-1}\psi_n(t)+\Psi_N(t)
$$
where
$$\psi_n(t)=(-i)^n\int_{ s\in \Delta_n^t}e^{-is_{n+1}H_0}\widetilde{V}e^{-is_nH_0}\cdots\widetilde{V}e^{-is_1H_0}\psi_0\dd s_1\cdots\dd s_{n+1}$$
and 
\begin{equation*}
	\Delta_n^t = \{    s \in \mathbb{R}_+^{n+1} \, | \, s_1+\cdots+s_{n+1}=t \}.
\end{equation*}
In \cite[Section 3.3]{ESY08}, the authors discretise the momenta and the number of terms in the potential $V$ :
$$
p\in\dfrac{1}{L}\mathbb{Z}^d\quad\text{and}\quad V'(x)=\sum_{\gamma=1}^Mv_\gamma V(x-y_\gamma)
$$
where $M$ is a random variable of Poisson law $\mathcal{P}(L)$.
Hence, in the Duhamel expansion, we can re-expand the iterated integrals as $\widetilde{V}$ is a sum. More formally, we set $\mathcal{I}=\llbracket 1,M\rrbracket\cup\{\vartheta\}$ the stories with $M$ collisions and:
$$
\forall\gamma\in\mathcal{I}, \quad W_\gamma=\begin{cases}
-\lambda^2\theta(-i\nabla)&\quad\text{if}\quad\gamma=\vartheta\\
\lambda v_\gamma B(\cdot-y_\gamma)&\quad\text{else}
\end{cases}
$$
and we can rewrite the terms of the Duhamel expansion:
$$
\psi_n(t)=\sum_{\gamma\in\mathcal{I}^n}\psi_{\gamma}(t)
$$
where
\begin{equation*}
	\begin{aligned}
\psi_{\gamma}(t)=(-i)^n\int_{ s\in  \Delta_n^t} & e^{-is_{n+1}H_0}W_{\gamma_n}e^{-is_nH_0}\cdots W_{\gamma_1}e^{-is_1H_0} \\ & \psi_0\dd s_1\cdots\dd s_{n+1}.
\end{aligned}
\end{equation*}
The structure of the sequences $\gamma$ in the above Duhamel expansion can become extremely complicated after several iterations. For this reason, in \cite{ESY07}, the authors introduce \emph{stopping rules} to control the complexity of the terms appearing in the Duhamel expansion. We briefly recall these rules.
\begin{definition}
Let $\gamma\in\mathcal{I}^n$. An immediate repetition $(a,a)$ in the sequence $\gamma$ is called a \emph{gate}. The \emph{skeleton} of $\gamma$ is defined by removing all gates from $\gamma$. Hence, we get a recursive definition for the set of skeleton indices:
$$
S(\gamma_1,\ldots,\gamma_n)=\begin{cases}
S(\gamma_1,\ldots,\gamma_{n-1})\;\text{if}\; \gamma_n=\vartheta\\
S(\gamma_1,\ldots,\gamma_{n-1})\; \text{if}\; \gamma_n=\gamma_{n-1}\\
S(\gamma_1,\ldots,\gamma_{n-1})\cup\{n\}\;\text{else}
\end{cases}
$$
We denote $k(\gamma)=\lvert S(\gamma)\rvert$ the length of the skeleton, $t_\vartheta(\gamma)=\#\{i\in\llbracket 1,n\rrbracket, \gamma_i=\vartheta\}$ the number of $\vartheta$ indexes in $\gamma$, and $$r(\gamma)=\dfrac{n-k(\gamma)+t_\vartheta(\gamma)}{2}$$ the number of $\lambda^2$ due to the gates and the $\theta$-counterterms.
\end{definition}
\begin{example}
If $\gamma=(a,b,b,c,c,c)$, then $S(\gamma)=\{1,6\}$ and the skeleton of $\gamma$ is $(a,c)$.
\end{example}
Instead of expanding all the stories until the same $N$, the authors stop each Duhamel branch when one of the following configurations is detected:
\begin{itemize}
\item $k(\gamma)=K$
\item $r(\gamma)=2$
\item a recollision: a label of the skeleton appears after a collision of the skeleton;
\item a triple collision: a label of the skeleton coincides with a gate;
\item a nest: two identical labels of the skeleton are separated only by gates or $\vartheta$.
\end{itemize}
where $K=\lfloor\lambda^{-\delta}\lambda^2 t\rfloor$ for sufficiently small $\delta>0$. This choice of $K$ is motivated by the fact that there are typically $\lambda t^2$ collisions up to $t$.
We can then identify five types of collision histories $\gamma$:
\begin{itemize}
\item $\text{nr}$ (non-repetitive): every repetition is a gate;
\item $\text{rec}$ (recollision): the last label of $\gamma$ repeats a skeleton label, with at least one skeleton label between them;
\item $\text{tri}$ (triple collision): the last label of $\gamma$ repeats a gate label;
\item $\text{nest}$ (nested collision): the last label of $\gamma$ repeats a skeleton label, with no skeleton label between them, excluding triple collisions;
\item $\text{last}$: the story has no repetition and its last interaction is not a part of the skeleton (it is a gate or a $\vartheta$).
\end{itemize}
We denote $\psi^{(r),\#}_k$ the sum of the contributions indexed by the stories $\gamma$ such that $(k(\gamma),r(\gamma))=(k,r)$ and of type $\#\in\{\text{nr},\text{rec},\text{tri},\text{nest},\text{last}\}$, so we get:
$$
\begin{aligned}
\psi(t)
={}&\sum_{k=0}^{K-1}\psi_k^{(\leqslant 1),\text{nr}}(t)
-i\int_0^t\,e^{-i(t-s)H}
\Bigg(\psi_{\star,K}^{(\leqslant 1),\text{nr}}(s)\\
&+\sum_{k=0}^K
\Big(
\psi_{\star,k}^{(2),\text{last}}(s)
+\psi_{\star,k}^{(\leqslant 1),\text{rec}}(s)
+\psi_{\star,k}^{(1),\text{nest}}(s)
+\psi_{\star,k}^{(1),\text{tri}}(s)
\Big)\Bigg) \dd s.
\end{aligned}
$$
where the $\star$ means that we do not perform the final free propagation. One of the main aims of \cite{ESY08} is to show the following theorem (see \cite[Theorem 2.2]{ESY08}).
\begin{theorem}
		\label{thm_2}
We have the following limit 
$$
\lim_{\lambda\to 0}\lim_{L\to +\infty}\mathbf{E}\left[\left\lVert\psi(t)-\sum_{k=0}^{K-1}\psi_{k}^{(0),\text{nr}}(t)\right\rVert_2^2\right]=0.
$$
\end{theorem}
Hence, only the non-repetitive histories contribute in $\psi$. Let us go back to the Wigner transform. If we denote $A_\varepsilon$ the operator associated to a Schwartz observable $O$ defined by $\langle O,W^\varepsilon_{\psi(t)}\rangle=\langle\psi(t),A_\varepsilon\psi(t)\rangle$, we get
$$
\begin{aligned}
&\left\lvert\mathbf{E}\left[\langle\psi(t),A_\varepsilon\psi(t)\rangle\right]
-\mathbf{E}\left[\langle\psi_{<K}^{(0),\text{nr}}(t),A_\varepsilon\psi_{<K}^{(0),\text{nr}}(t)\rangle
\right]\right\rvert\\\leqslant &
\lVert A_\varepsilon\rVert
\left(
\mathbf{E}\left[\lVert\psi(t)\rVert_2^2\right]^{1/2}
+\mathbf{E}\left[\lVert\psi_{<K}^{(0),\text{nr}}(t)\rVert_2^2\right]^{1/2}
\right)\mathbf{E}\left[\lVert\psi(t)-\psi_{<K}^{(0),\text{nr}}(t)\rVert_2^2\right]^{1/2}\underset{\lambda\to 0}{\longrightarrow}0.
\end{aligned}
$$
The previous point shows that only the non-repetitive histories contribute to the observable. In \cite{ESY08}, the authors prove the following theorem.
\begin{theorem}
	\label{thm_3}
For $\kappa,\delta$ sufficiently small, when $\lambda\to 0$, we have
$$
\lim_{L\to +\infty}\mathbf{E}\left[\left\lVert\psi_{k}^{(0),\text{nr}}(t)\right\rVert_2^2\right]=V_\lambda(t,k)+O\left(\lambda^{\frac{1}{3}-\left(6+\frac{11}{2}d\right)\kappa-O(\delta)}\right)
$$
and
$$
\lim_{L\to +\infty}\left\langle\widehat{O_L},\mathbf{E}\left[\widehat{W^\varepsilon_{\psi_k^{(0),\text{nr}}(t)}}\right]\right\rangle=W_\lambda(t,k,O)+O\left(\lambda^{\frac{1}{3}-\left(6+\frac{11}{2}d\right)\kappa-O(\delta)}\right)
$$
where $O_L(x,v)=\chi_L(x)O(x,v)$ with $\chi_L$ a truncation map around $0$ and $V_\lambda,W_\lambda$ are defined in \cite[Theorem 5.2]{ESY08}.
\end{theorem}
The proof of this theorem relies on a diagrammatic analysis. In \cite{ESY08}, the first point is not directly used to show the final theorem, whereas the second point is. The first point simplifies some computations and the proof of the second point is almost the same, so the authors of \cite{ESY08} showed only the first point. To show the first point, we expand $\mathbf{E}\left[\left\lVert\psi_{k}^{(0),\text{nr}}(t)\right\rVert_2^2\right]$:
$$
\mathbf{E}\left[\left\lVert\psi_{k}^{(0),\text{nr}}(t)\right\rVert_2^2\right]=\sum_{\gamma_1,\gamma_2\in\Gamma_k^{\text{nr}}}\mathbf{E}\left[\langle \psi_{\gamma_1}(t),\psi_{\gamma_2}(t)\rangle\right]
$$
where $\Gamma_k^{\text{nr}}$ is the subset of $\llbracket 1,M\rrbracket^k$ which contains the non-repetitive sequences. The random variables $v_\gamma$ are independent, centred and reduced, then a pair $(\gamma_1,\gamma_2)$ gives a non-zero term in the last sum only if there exists a permutation $\sigma\in\mathfrak{S}_k$ such that $\gamma_2=\gamma_1\circ\sigma$. Hence, using the Fourier transform
$$
\mathbf{E}\left[\left\lVert\psi_{k}^{(0),\text{nr}}(t)\right\rVert_2^2\right]=\lambda^{2k}\sum_{\sigma\in\mathfrak{S}_k}V_t(\sigma)
$$
where
$$
\begin{aligned}
V_t(\sigma)=\int_{(\mathbb{R}^d)^{k+1}}\int_{(\mathbb{R}^d)^{k+1}} &F_t(\mathbf{p})\overline{F_t(\widetilde{\mathbf{p}})}\delta(p_{k+1}-\widetilde{p}_{k+1})\\&\prod\limits_{j=1}^k\delta\left(p_{j+1}-p_j-\widetilde{p}_{\sigma(j)+1}+\widetilde{p}_{\sigma(j)}\right) \dd \mathbf{p}\dd\widetilde{\mathbf{p}},
\end{aligned}$$
$$F_t(\mathbf{p})=\dfrac{ie^{\eta t}}{2\pi}\widehat{\psi_0}(p_1)\mathcal{B}(\mathbf{p})\int_\mathbb{R}e^{-it\alpha}\prod_{j=1}^{k+1}\dfrac{1}{\alpha-\omega(p_j)+i\eta} \dd \alpha,$$
and
$$
\mathcal{B}(\mathbf{p})=\prod\limits_{j=1}^k\widehat{B}(p_{j+1}-p_j)
$$
where $\eta$ is some regularisation parameter. We will take $\eta=\lambda^{2+\kappa}$. Let $\sigma\in\mathfrak{S}_k$. The constraints in the definition of $V_t(\sigma)$ are
$$
\forall j\in\llbracket 1,k\rrbracket, \quad  p_{j+1}-p_j=\widetilde{p}_{\sigma(j)+1}-\widetilde{p}_{\sigma(j)}\quad\text{and}\quad \widetilde{p}_{k+1}=p_{k+1},
$$
and we rewrite them $\widetilde{\mathbf{p}}=T_\sigma(\mathbf{p})$ where $T_\sigma:(\mathbb{R}^d)^{k+1}\to(\mathbb{R}^d)^{k+1}$ is a linear map. We then get
$$
\begin{aligned}
V_t(\sigma)=&\dfrac{e^{2\eta t}}{(2\pi)^2}\int_{\mathbb{R}^2} e^{it(\beta-\alpha)}\int_{(\mathbb{R}^d)^{k+1}}\left\lvert\widehat{\psi_0}(p_1)\right\rvert^2\mathcal{B}(\mathbf{p})\overline{\mathcal{B}(T_\sigma(\mathbf{p}))}\\&\prod_{j=1}^{k+1}\dfrac{1}{\alpha-\omega(p_j)+i\eta}\dfrac{1}{\beta-\overline{\omega(T_\sigma(\mathbf{p})_j)}-i\eta} \dd \mathbf{p} \dd\alpha\dd\beta.
\end{aligned}
$$
\begin{definition}[Tower matrix]
	 \label{tower_matrix}
A matrix $M\in\{0,-1,1\}^{(k+1)\times (k+1)}$ is called a tower matrix if, for every column index $j\in\llbracket 1,k+1\rrbracket$, there exist indices $t(j),b(j)$ and a sign $\varepsilon_j\in\{-1,1\}$ such that
$$
\forall i\in\llbracket 1,k\rrbracket, \quad M_{ij}=\begin{cases}
\varepsilon_j&\text{if}\quad t(j)\leqslant i\leqslant b(j)\\
0&\text{else}
\end{cases}
$$
The tower of the column $j$ is the vector $(M_{ij})_{t(j)\leqslant i\leqslant b(j)}$ and the indices $t(j),b(j)$ are respectively the \emph{top} and the \emph{bottom} of the $j$-th tower. If $\sigma\in\mathfrak{S}_k$, the tower matrix associated to $\sigma$ is defined by:
$$
\forall i,j\in\llbracket 1,k+1\rrbracket, \quad  M_{ij}(\sigma)=\begin{cases}
1&\quad\text{if}\quad \sigma(j-1)<i\leqslant \sigma(j)\\
-1&\quad\text{if}\quad \sigma(j)<i\leqslant \sigma(j-1)\\
0&\quad\text{else}
\end{cases}
$$
where we set $(\sigma(0),\sigma(k+1))=(0,k+1)$.
Hence, the $j$-th column has a tower of height $\lvert\sigma(j)-\sigma(j-1)\rvert$.
\end{definition}
The modulus of the propagator of interest is defined as follows 
$$
R_\alpha(p)=\dfrac{1}{\lvert\alpha-\omega(p)+i\eta\rvert}.
$$
The aim of the Erdős–Salmhofer-Yau algorithm is to establish the following estimate for any permutation $\sigma$
$$
E(M(\sigma))
\leqslant
C\left(
\lambda^{
\frac{1}{3}-
\left(1+\frac{3}{2}d\right)\kappa-
O(\delta)}
\right)^{\deg(\sigma)}
\lvert\log(\eta)\rvert^2
$$
where $\deg(\sigma)=k-\lvert I_\ell\rvert$ (see Definition \ref{def_peak_valley}) and $E(M)$ is defined by
\begin{equation}
\label{eq:E}
\begin{aligned}
E(M)=&
\sup_{\widetilde{\mathbf{u}}}
\lambda^{2k}\int_{-Y}^{Y}\int_{-Y}^{Y}
\int_{B(0,\zeta)^{k+1}}
\lvert\mathcal{B}(\mathbf{p})\rvert
\lvert\mathcal{B}(M\mathbf{p}+\widetilde{\mathbf{u}}) \rvert \\ & 
\left\lvert\widehat\psi_0(p_1)\right\rvert
\left\lvert\widehat\psi_0(p_1+\widetilde{u}_1)\right\rvert
\prod_{j=1}^{k+1}
R_\alpha(p_j)
R_\beta(\widetilde{p}_j) \dd\alpha\dd\beta \prod_{j=1}^{k+1}\dd p_j
\end{aligned}
\end{equation}
where we note \begin{equation*}\widetilde{\mathbf{p}}=\left(\sum\limits_{j=1}^{k+1}M_{ij}p_j+\widetilde{u}_i\right)_{i\in\llbracket 1,k+1\rrbracket} \quad \text{and} \quad Y=\dfrac{1}{\lambda^{100}}.
	\end{equation*}
We can remark that \begin{equation*}
	T_\sigma(\mathbf{p})_i=\sum\limits_{j=1}^{k+1}M_{ij}p_j, \quad  \text{and}  \quad \dfrac{e^{2\eta t}}{(2\pi)^2}E(M(\sigma))\geqslant\lambda^{2k} \lvert V^{\text{tr}}_t(\sigma)\rvert
	\end{equation*} where $V^{\text{tr}}_t(\sigma)$ is obtained by replacing $\displaystyle\int_{\mathbb{R}^2}\dd\alpha\dd\beta$ by $\displaystyle\int_{[-Y,Y]^2}\dd\alpha\dd\beta$ in the definition of $V_t(\sigma)$.
This estimate is very close in status to the rigidity theorem established by Deng and Hani in \cite{DH23}. To establish this estimate, Erdős, Salmhofer and Yau prove the following estimates, where we denote $\lVert q\rVert_\star=\min(\lVert q\rVert,1)+\eta$ and $C$ is a generic constant:
 \begin{equation}\tag{E1}\label{eq:E1}
\sup\limits_{(\alpha,p)\in [-Y,Y]\times\mathbb{R}^d}
R_\alpha(p)\leqslant\dfrac{1}{\eta}.
\end{equation}
 \begin{equation}\tag{E2}\label{eq:E2}
\sup_{\alpha\in [-Y,Y]}
\int_{B(0,\zeta)}R_\alpha(p)\dd p
\leqslant C\zeta^{d-2}\lvert\log(\eta)\rvert.
\end{equation}
 \begin{equation}\tag{E3}\label{eq:E3}
\sup_{(\alpha,r)\in [-Y,Y]\times\mathbb{R}^d}
\int_{B(0,\zeta)}
\dfrac{R_\alpha(p)}{\lVert p-r\rVert_\star}\dd p
\leqslant C\zeta^{d-2}\lvert\log(\eta)\rvert.
\end{equation}
 For $q\in\mathbb{R}^d$ such that $\lVert q\rVert\leqslant \dfrac{C_0}{\lambda}$
\begin{equation}\tag{E4}\label{eq:E4}
\sup_{\alpha,\beta\in\mathbb{R}}
\int_{B(0,\zeta)}
R_\alpha(p)R_\beta(p+q)\dd p
\leqslant
C\dfrac{\zeta^{d-3}\lvert\log(\eta)\rvert^2}{\lVert q\rVert_\star}.
\end{equation}
 For $\eta\in [\lambda^3,\lambda^2]$ and $q\in\mathbb{R}^d$ such that $\lVert q\rVert\leqslant\dfrac{C_0}{\lambda}$ :
\begin{equation}\tag{E5}\label{eq:E5}
\sup_{(\alpha,\beta,r)\in\mathbb{R}^2\times\mathbb{R}^d}
\int_{B(0,\zeta)}
\dfrac{R_\alpha(p)R_\beta(p+q)}
{\lVert p-r\rVert_\star}\dd p
\leqslant
C\dfrac{\eta^{-\frac12}\zeta^{d-3}\lvert\log(\eta)\rvert^2}
{\lVert q\rVert_\star}.
\end{equation}
 For $q\in\mathbb{R}^d$ such that $\lVert q\rVert\leqslant\dfrac{C_0}{\lambda}$ 
\begin{equation}\tag{E6}\label{eq:E6}
\sup_{(\alpha,\beta)\in[-Y,Y]^2}
\int_{B(0,\zeta)^2}
R_\alpha(p)R_\alpha(p')
R_\beta(p-p'+q)\dd p\dd p'
\leqslant C\zeta^{2d-5}\lvert\log(\eta)\rvert^3.
\end{equation}
 For $q\in\mathbb{R}^d$ such that $\lVert q\rVert\leqslant\dfrac{C_0}{\lambda}$ and for $\Phi$ of the form $\Phi(p,p') \in \{ p , p+p', p-p'\}$,  we have
\begin{equation}\tag{E7}\label{eq:E7}
\begin{aligned}
&\sup_{(\alpha,\beta,r)\in[-Y,Y]^2\times\mathbb{R}^d}
\int_{B(0,\zeta)^2}
\dfrac{
R_\alpha(p)R_\alpha(p')
R_\beta(p-p'+q)
}{
\lVert\Phi(p,p')-r\rVert_\star
}\dd p\dd p'\\
&\hspace{3cm}
\leqslant C\eta^{-\frac{1}{2}}\zeta^{2d-5}\lvert\log(\eta)\rvert^3.
\end{aligned}
\end{equation}
\begin{equation}\tag{E8}\label{eq:E8}
\lambda^2\int_{\mathbb{R}^d}
\lvert\widehat{B}(p-q)\rvert^2
R_\alpha(p)^2\dd p
\leqslant
1+C_0\lambda^{-12\kappa}
\left(\lambda+
\lvert\alpha-\omega(q)\rvert^{\frac{1}{2}}\right).
\end{equation}
It should be noted that, in all these estimates, there are at most three propagators present in the integrals, and at most one singularity appears on the right-hand side. This last point will prevent the accumulation of undesirable singularities.

\section{A ``naive" example}
\label{sec:3example}
The key idea for estimating $E(M(\sigma))$ is to order the variables in such a way as to make use of the pairwise estimates as many times as possible. Let us illustrate this with a complete example. Suppose that $\sigma=(2\,4\,1\,3)$, which gives the tower matrix
$$
M(\sigma)=\begin{pmatrix}
1&0&0&0&0\\
1&0&-1&1&0\\
0&-1&1&1&0\\
0&-1&1&0&1\\
0&0&0&0&1
\end{pmatrix}
$$
so that
$$
\begin{cases}
\widetilde{p}_1=p_1+\widetilde{u}_1\\
\widetilde{p}_2=p_1-p_3+p_4+\widetilde{u}_2\\
\widetilde{p}_3=p_2-p_3+p_4+\widetilde{u}_3\\
\widetilde{p}_4=p_2-p_3+p_5+\widetilde{u}_4\\
\widetilde{p}_5=p_5+\widetilde{u}_5
\end{cases}
$$
The quantity to be estimated is of the form
$$
\begin{aligned}
E(M)=&
\lambda^8\sup_{\widetilde{\mathbf{u}}}
\int_{[-Y,Y]^2}\dd\alpha\dd\beta
\int_{B(0,\zeta)^5}
\dd p_1\cdots\dd p_5\\
&\times
\lvert\mathcal{B}(\mathbf{p})\rvert
\lvert\mathcal{B}(M\mathbf{p}+\widetilde{\mathbf{u}})\rvert\\
&\times
\lvert\widehat{\psi}_0(p_1)\rvert
\lvert\widehat{\psi}_0(p_1+\widetilde{u}_1)\rvert\\
&\times
R_\alpha(p_1)R_\alpha(p_2)R_\alpha(p_3)
R_\alpha(p_4)R_\alpha(p_5)\\
&\times R_\beta(p_1+\widetilde{u}_1)\\
&\times R_\beta(p_1-p_3+p_4+\widetilde{u}_2)\\
&\times R_\beta(p_2-p_3+p_4+\widetilde{u}_3)\\
&\times R_\beta(p_2-p_3+p_5+\widetilde{u}_4)\\
&\times R_\beta(p_5+\widetilde{u}_5).
\end{aligned}
$$
The factors $\widehat{B},\widehat{\psi_0}$ are uniformly bounded, which gives
$$
\begin{aligned}
E(M(\sigma))\leqslant C\lambda^8\sup_{\widetilde{\mathbf{u}}}
\int_{[-Y,Y]^2}\dd\alpha\dd\beta
&\int_{B(0,\zeta)^5}
\dd p_1\cdots\dd p_5\\
&R_\alpha(p_1)R_\alpha(p_2)R_\alpha(p_3)R_\alpha(p_4)R_\alpha(p_5)\\
&\times R_\beta(p_1+\widetilde{u}_1)\\
&\times R_\beta(p_1-p_3+p_4+\widetilde{u}_2)\\
&\times R_\beta(p_2-p_3+p_4+\widetilde{u}_3)\\
&\times R_\beta(p_2-p_3+p_5+\widetilde{u}_4)\\
&\times R_\beta(p_5+\widetilde{u}_5).
\end{aligned}
$$
The term $R_\beta(p_1+\widetilde{u}_1)$ is problematic because $p_1$ appears in another propagator $\beta$. We therefore use \eqref{eq:E1} $$R_\beta(p_1+\widetilde{u}_1)\leqslant\dfrac{1}{\eta}.$$ The momentum $p_1$ appears in only two other factors: $R_\alpha(p_1)R_\beta(p_1-p_3+p_4+\widetilde{u}_2)$, which allows us to apply \eqref{eq:E4}
$$
\int_{B(0,\zeta)}R_\alpha(p_1)R_\beta(p_1-p_3+p_4+\widetilde{u}_2)\dd p_1\leqslant C\dfrac{\zeta^{d-3}\lvert\log(\eta)\rvert^2}{\lVert p_4-p_3+\widetilde{u}_2\rVert_\star},
$$
which gives
$$
\begin{aligned}
E(M(\sigma))\leqslant C\lambda^8\times \eta^{-1}\zeta^{d-3}\lvert\log(\eta)\rvert^2\sup_{\widetilde{\mathbf{u}}}
&\int_{[-Y,Y]^2}\dd\alpha\dd\beta
\int_{B(0,\zeta)^4}\dd p_2\dd p_3\dd p_4\dd p_5\\
&R_\alpha(p_2)R_\alpha(p_3)R_\alpha(p_4)R_\alpha(p_5)\\
&\times R_\beta(p_2-p_3+p_4+\widetilde{u}_3)\\
&\times R_\beta(p_2-p_3+p_5+\widetilde{u}_4)\\
&\times R_\beta(p_5+\widetilde{u}_5)\\
&\times\dfrac{1}{\lVert p_4-p_3+\widetilde{u}_2\rVert_\star}.
\end{aligned}
$$
The right-hand side contains a singularity at $p_4-p_3+\widetilde{u}_2$. To ensure that this does not carry over to the next step, we must integrate with respect to $p_3$ or $p_4$. We choose to integrate with respect to $p_4$ by applying the estimate \eqref{eq:E5} 
$$
\int_{B(0,\zeta)}\dfrac{R_\alpha(p_4)R_\beta(p_4+p_2-p_3+\widetilde{u}_3)}{\lVert p_4-p_3+\widetilde{u}_2\rVert_\star}\dd p_4\leqslant C\dfrac{\eta^{-\frac{1}{2}}\zeta^{d-3}\lvert\log(\eta)\rvert^2}{\lVert p_2-p_3+\widetilde{u}_3\rVert_\star},
$$
which gives
$$
\begin{aligned}
E(M(\sigma))\leqslant& C\lambda^8\times C\eta^{-1}\zeta^{d-3}\lvert\log(\eta)\rvert^2\times \eta^{-\frac{1}{2}}\zeta^{d-3}\lvert\log(\eta)\rvert^2\\&\sup_{\widetilde{\mathbf{u}}}\int_{[-Y,Y]^2}\dd\alpha\dd\beta
\int_{B(0,\zeta)^3}\dd p_2\dd p_3\dd p_5\\
&R_\alpha(p_2)R_\alpha(p_3)R_\alpha(p_5)\\
&\times R_\beta(p_2-p_3+p_5+\widetilde{u}_4)\\
&\times R_\beta(p_5+\widetilde{u}_5)\\
&\times\dfrac{1}{\lVert p_2-p_3+\widetilde{u}_3\rVert_\star}
\end{aligned}
$$
The right-hand side contains a singularity at $p_2-p_3+\widetilde{u}_3$. To ensure that this does not carry over to the next step, we must integrate with respect to $p_2$ or $p_3$. We choose to integrate with respect to $p_2,p_3$ by applying the estimate \eqref{eq:E7}
$$
\int_{B(0,\zeta)^2}\dfrac{R_\alpha(p_2)R_\alpha(p_3)R_\beta(p_2-p_3+p_5+\widetilde{u}_4)}{\lVert p_2-p_3+\widetilde{u}_3\rVert_\star}\dd p_2\dd p_3\leqslant C\eta^{-\frac{1}{2}}\zeta^{2d-5}\lvert\log(\eta)\rvert^3,
$$
which gives
$$
\begin{aligned}
E(M(\sigma))\leqslant &C\lambda^8\times C\eta^{-1}\zeta^{d-3}\lvert\log(\eta)\rvert^2\times \eta^{-\frac{1}{2}}\zeta^{d-3}\lvert\log(\eta)\rvert^2\times\eta^{-\frac{1}{2}}\zeta^{2d-5}\lvert\log(\eta)\rvert^3\\& \sup_{\widetilde{\mathbf{u}}}\int_{[-Y,Y]^2}\dd\alpha\dd\beta
\int_{B(0,\zeta)}\dd p_5R_\alpha(p_5)R_\beta(p_5+\widetilde{u}_5).
\end{aligned}
$$
The following estimate is available $$\displaystyle \sup_{p\in\mathbb{R}^d}\int_{[-Y,Y]}R_\alpha(p) \dd\alpha \leqslant CL,$$ so
\begin{equation*}
	\begin{aligned}
E(M(\sigma))\leqslant & C\lambda^8\times C\eta^{-1}\zeta^{d-3}\lvert\log(\eta)\rvert^2\times \eta^{-\frac{1}{2}}\zeta^{d-3}\lvert\log(\eta)\rvert^2 \\ & \times\eta^{-\frac{1}{2}}\zeta^{2d-5}\lvert\log(\eta)\rvert^3\times \zeta^d\lvert\log(\eta)\rvert^2,
\end{aligned}
\end{equation*}
which can be rewritten as $E(M(\sigma))\leqslant C\lambda^8\eta^{-2}\zeta^{5d-11}\lvert\log(\eta)\rvert^9$. We substitute $\eta,\zeta$ with their expressions $\eta=\lambda^{2+\kappa},\zeta=\lambda^{-\kappa-3\delta}$ 
$$
E(M)\leqslant C\lambda^{4-(5d-9)\kappa-(15d-33)\delta}\lvert\log(\eta)\rvert^9\leqslant C\lambda^{3-\left(\frac{5}{2}+5d\right)\kappa-15d\delta}\lvert\log(\eta)\rvert^2.
$$
\section{The concept of pivot}
\label{sec:4pivot}
We return to the general case where the permutation $\sigma\in\mathfrak{S}_k$ is arbitrary. In \cite{ESY07}, the rows of $M(\sigma)$ are processed in ascending order of index: this approach is clearly not greedy. As a non-greedy approach, this method is not optimal, although it does allow a sufficient estimate to be obtained in this case. Other non-greedy but slightly optimised approaches, such as Prim's algorithm,  have since been developed, notably in \cite{LS11} and \cite{dSST25}. The greedy approach to solving this type of problem was first implemented in \cite{DHM25} and \cite{DH23} to solve the sixth Hilbert problem: it is precisely this greedy approach that was missing from a detailed understanding of the combinatorial nature of these iterated integrals.

\medskip

Before diving into the mechanism of the Erd\H{o}s-Salmhofer-Yau algorithm, let us recall \cite[Definition 8.3]{ESY08}.
\begin{definition} \label{def_peak_valley}
For all $i\in\llbracket 1,k\rrbracket$, the index $i$ is of type:
\begin{itemize}
\item peak if $\sigma(j)<\min(\sigma(j-1),\sigma(j+1))$
\item valley if $\sigma(j)>\max(\sigma(j-1),\sigma(j+1))$
\item ladder if $i$ is not a valley and $\sigma(j)-1\in \{\sigma(j-1),\sigma(j+1)\}$
\item slope if $i$ is neither a peak nor a valley nor a ladder.
\end{itemize}
We denote $I_p,I_v,I_\ell,I_s$ the sets of peak, valley, ladder and slope indexes.
\end{definition}

In the next proposition, we introduce the choice of a pivot

\medskip
\begin{proposition}[Choice of the pivot column]
\label{prop4.2}
Suppose that, having reached line $i$,  the propagators $R_\beta(\widetilde{p}_1),\ldots,R_\beta(\widetilde{p}_{i-1})$ have been processed. We are looking for the index $j$ of the next variable $p_j$ to be integrated. Such an index must satisfy two conditions:
\begin{itemize}
\item The $i$-th propagator $R_\beta(\widetilde{p}_i)$ depends on $p_j$, that is $M_{ij}\neq 0$ 
\item The subsequent propagators must not depend on $p_j$, that is $\forall i'>i, M_{i'j}=0$.
\end{itemize}
These two conditions are equivalent to the fact that $i$ is at the bottom of the $j$-th column $b(j)=i$. We then denote by $c(i)$ a column index such that $b(c(i))=i$ : the $c(i)$-th column is called the \emph{pivot column} of the $i$-th row. Note that $c(i)$ exists if $i$ is not a peak, and is unique if $i$ is not a valley (if $i$ is a valley, there are two such indices, denoted $c(i),\widetilde{c}(i)$ with $c(i)<\widetilde{c}(i)$).

If $i$ is neither a peak nor a valley, then integrating the pivot variable $p_{c(i)}$ produces:
$$
\int_{B(0,\zeta)}R_\alpha(p_{c(i)})R_\beta(\widetilde{p}_{i})\dd p_{c(i)}\leqslant C\dfrac{\zeta^{d-3}\lvert\log(\eta)\rvert^2}{\lVert q_i\rVert_\star}
$$
where $q_i=\sum\limits_{j\neq c(i)}M_{ij}p_j+\widetilde{u}_i$.
\end{proposition}
\begin{proof}
We have $$\widetilde{p}_i=\pm p_{c(i)}+q_i$$ where $$q_i=\sum\limits_{j\neq c(i)}M_{ij}p_j+\widetilde{u}_i$$ does not depend on $p_{c(i)}$. As $M_{i',c(i)}=0$ if $i'>i$, we can then isolate in the $i$-th iterated integral the integral $$\displaystyle \int_{B(0,\zeta)}R_\alpha(p_{c(i)})R_\beta(\pm p_{c(i)}+q_i)\dd p_{c(i)}.$$ The expression \eqref{eq:E4} then allows us to integrate with respect to $p_{c(i)}$ 
$$
\int_{B(0,\zeta)}R_\alpha(p_{c(i)})R_\beta(\widetilde{p}_{i})\dd p_{c(i)}\leqslant C\dfrac{\zeta^{d-3}\lvert\log(\eta)\rvert^2}{\lVert q_i\rVert_\star}.
$$
\end{proof}

\section{New graph representation and cutoff algorithm}
\label{sec:5new}
We start this section by defining a new class of graphs in order to perform the Erd\H{o}s-Salmhofer-Yau algorithm with a new insight. Let $\sigma\in\mathfrak{S}_k$.
\begin{definition}[Oriented bicolour graph]
We define the oriented bicolour graph $G_\sigma=(V,E_\text{blue},E_\text{black})$ by
\begin{itemize}
\item $V=\llbracket 0,k+1\rrbracket$
\item $E_\text{blue}=\{(\sigma(j-1),\sigma(j)),j\in\llbracket 1,k+1\rrbracket\}$, $E_\text{black}=\{(i-1,i),i\in\llbracket 1,k+1\rrbracket\}$.
\end{itemize}
We set $e_i=(i-1,i)$ the $i-$th black edge, and $T_j=(\sigma(j-1),\sigma(j))$ the $j$-th blue edge. We also denote $\ell(T),r(T)$ the left and right vertices of a blue edge $T$, and $\lvert T\rvert=r(T)-\ell(T)$ the length of $T$, and $C(T)=\{T\}\cup\{e_i,i\in\llbracket \ell(T)+1,r(T)\rrbracket\}$ the fundamental cycle associated to $T$.
\end{definition}
\begin{example}
The graph associated to the permutation $\sigma=(2\,4\,1\,3)$ is
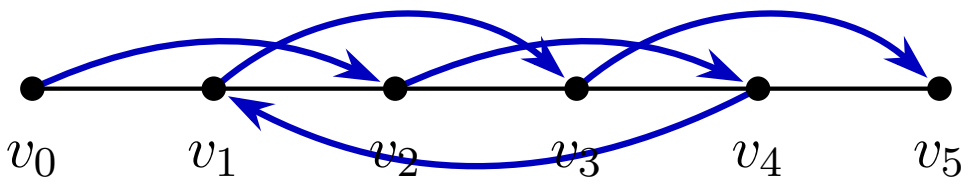
\begin{figure}[h]
\centering
\begin{tikzpicture}[
x=1.2cm,
 y=1cm,
line cap=round,
 line join=round,
 >={Stealth[length=3mm,width=2mm]}
]
\foreach \j in {0,...,5}{
    \coordinate (V\j) at (\j,0);
}
\foreach \j in {0,...,4}{
    \pgfmathtruncatemacro{\next}{\j+1}
    \draw[black,thick] (V\j)--(V\next);
}
\draw[blue!75!black,very thick,->,shorten >=3pt]
    (V0) to[bend left=25] (V2);
\draw[blue!75!black,very thick,->,shorten >=3pt]
    (V2) to[bend left=25] (V4);
\draw[blue!75!black,very thick,->,shorten >=3pt]
    (V4) to[bend left=28] (V1);
\draw[blue!75!black,very thick,->,shorten >=3pt]
    (V1) to[bend left=42] (V3);
\draw[blue!75!black,very thick,->,shorten >=3pt]
    (V3) to[bend left=42] (V5);
\foreach \j in {0,...,5}{
    \fill[black] (V\j) circle (2.3pt);
    \node[below=6pt] at (V\j) {$v_{\j}$};
}
\end{tikzpicture}
\end{figure}
\end{example}
\begin{definition}
Let $i\in\llbracket 1,k+1\rrbracket$. We set $\mathcal{T}_i=\{T\in E_\text{blue},r(T)=i\}$ and $\mathcal{H}=\{h\in\llbracket 1,k\rrbracket, \exists T\in\mathcal{T}_h,\lvert T\rvert\geqslant 2\}$. If $h\in\mathcal{H}\setminus\{\max(\mathcal{H})\}$, we denote $h^+=\min\{h'\in\mathcal{H},h'>h\}$ the successor of $h$ in $\mathcal{H}$.
\end{definition}
\begin{remark}
The tower associated to the column index $j$ is the interval of integers between $\sigma(j-1)$ and $\sigma(j)$. Hence, a tower can be represented as a blue edge $T_j$.
\end{remark}
The following proposition allows us to express $c(i)$ in terms of the bicolour representation.
\begin{proposition}
\label{prop5.4}
Let $i\in\llbracket 1,k\rrbracket$. We have $\mathcal{T}_i\neq\emptyset$ if and only if $i$ is not a peak and, in this case, $T_{c(i)}=\argmax_{T\in\mathcal{T}_i}\lvert T\rvert$.
\end{proposition}
\begin{proof}
By construction of the bicolour graph, we have $\mathcal{T}_i=\{T_j,b(j)=i\}$, hence $\mathcal{T}_i=\emptyset$ if and only if $i$ is a peak. Otherwise, by definition of $c(i)$
$$
c(i)=\argmin_{b(j)=i} t(j).
$$
Moreover for all $T_j\in\mathcal{T}_i$, we have $$\lvert T_j\rvert=b(j)-t(j)+1=i-t(j)+1,$$ so minimising $t(j)$ is maximising $\lvert T_j\rvert$, hence
$$
T_{c(i)}=\argmax_{T\in\mathcal{T}_i}\lvert T\rvert.
$$
\end{proof}
\begin{proposition}
\label{prop5.5}
Let $i\in\llbracket 1,k\rrbracket$. We have $\lvert\mathcal{T}_i\rvert=2$ if and only if $i$ is a valley and, in this case, $T_{\widetilde{c}(i)}=\argmin_{T\in\mathcal{T}_i}\lvert T\rvert$.
\end{proposition}
\begin{proof}
We have
$$
\lvert\mathcal{T}_i\rvert=2\iff \lvert\{j,b(j)=i\}\rvert=2\iff i\in I_v.
$$
In this case, $\mathcal{T}_i=\{T_{c(i)},T_{\widetilde{c}(i)}\}$. Moreover, we have $t(c(i))<t(\widetilde{c}(i))$ and $b(c(i))=b(\widetilde{c}(i))=i$, so
$$
\lvert T_{c(i)}\rvert=i-t(c(i))+1>i-t(\widetilde{c}(i))+1=\lvert T_{\widetilde{c}(i)}\rvert,
$$
then $T_{\widetilde{c}(i)}=\argmin_{T\in\mathcal{T}_i}\lvert T\rvert$.
\end{proof}
\begin{definition}
Let $h\in\mathcal{H}\setminus\{\max(\mathcal{H})\}$ such that $\lvert\mathcal{T}_h\rvert=1$. The edge $e_h$ is said to be covered if and only if $e_h\in C(T_{c(h^+)})$.
\end{definition}
\begin{proposition}
\label{prop5.7}
Let $h\in\mathcal{H}$ such that $\lvert\mathcal{T}_h\rvert=1$. The index $h$ is covered if and only if the edge $e_h$ is.
\end{proposition}
\begin{proof}
First, we remark that $h\in I_s$ is equivalent to $h\in\mathcal{H}\setminus\{\max(\mathcal{H})\}$ and $\lvert\mathcal{T}_h\rvert=1$. The index $h$ is covered if and only if $t(c(h^+))\leqslant h$, and we have
$$
t(c(h^+))\leqslant h\iff \ell(T_{c(h^+)})+1\leqslant h\iff e_h\in C(T_{c(h^+)}).
$$
\end{proof}
\begin{proposition}
\label{prop5.8}
Let $i\in\llbracket 1,k\rrbracket$. We can establish a correspondence between the nature of $\sigma(i)$ and some pattern in $G_\sigma$:
\begin{itemize}
\item $\sigma(i)$ is a peak if and only if one of the following patterns occurs
\par\noindent
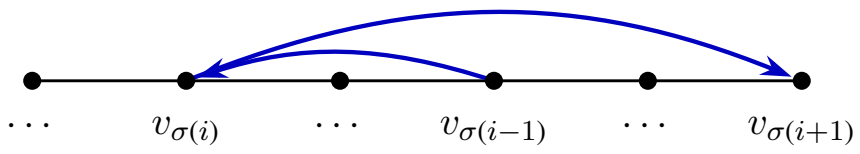
\begin{minipage}{\linewidth}
\centering
\begin{minipage}[t]{0.48\linewidth}
\centering
\resizebox{\linewidth}{!}{%
\begin{tikzpicture}[
  x=1.5cm,y=1cm,
  line cap=round,line join=round,
  >={Stealth[length=3mm,width=2mm]}
]
 \foreach \j in {0,...,5}{
    \coordinate (V\j) at (\j,0); }
    \foreach \j in {0,...,4}{
        \pgfmathtruncatemacro{\next}{\j+1}
    \draw[black,thick] (V\j)--(V\next);
    }
    \draw[blue!75!black,very thick,->,shorten >=3pt]
        (V3) to[bend right=18] (V1);
    \draw[blue!75!black,very thick,->,shorten >=3pt]
        (V1) to[bend left=22] (V5);
    \foreach \j in {0,...,5}{
        \fill[black] (V\j) circle (2.5pt);
 }
    \node[below=6pt] at (V0) {$\cdots$};
  \node[below=6pt] at (V1) {$v_{\sigma(i)}$};
 \node[below=6pt] at (V2) {$\cdots$};
    \node[below=6pt] at (V3) {$v_{\sigma(i-1)}$};
  \node[below=6pt] at (V4) {$\cdots$};
 \node[below=6pt] at (V5) {$v_{\sigma(i+1)}$};
\end{tikzpicture}%
}
\captionof*{figure}{Case 1: $\sigma(i)<\sigma(i-1)<\sigma(i+1)$}
\end{minipage}
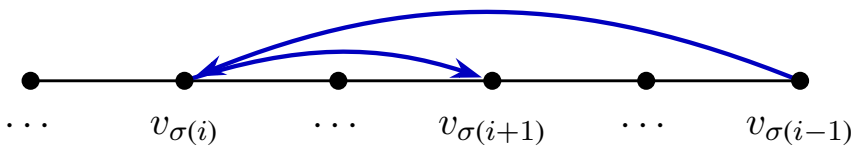
\hfill
\begin{minipage}[t]{0.48\linewidth}
\centering
\resizebox{\linewidth}{!}{%
\begin{tikzpicture}[
    x=1.5cm,y=1cm,
 line cap=round,line join=round,
 >={Stealth[length=3mm,width=2mm]}
]\foreach \j in {0,...,5}{
    \coordinate (V\j) at (\j,0);
    }
 \foreach \j in {0,...,4}{
    \pgfmathtruncatemacro{\next}{\j+1}
    \draw[black,thick] (V\j)--(V\next);
    }
    \draw[blue!75!black,very thick,->,shorten >=3pt]
 (V5) to[bend right=22] (V1);\draw[blue!75!black,very thick,->,shorten >=3pt]
    (V1) to[bend left=18] (V3);
 \foreach \j in {0,...,5}{
    \fill[black] (V\j) circle (2.5pt);
}
 \node[below=6pt] at (V0) {$\cdots$}; \node[below=6pt] at (V1) {$v_{\sigma(i)}$};
 \node[below=6pt] at (V2) {$\cdots$};
 \node[below=6pt] at (V3) {$v_{\sigma(i+1)}$};
   \node[below=6pt] at (V4) {$\cdots$};
 \node[below=6pt] at (V5) {$v_{\sigma(i-1)}$};
\end{tikzpicture}%
}
\captionof*{figure}{Case 2: $\sigma(i)<\sigma(i+1)<\sigma(i-1)$}
\end{minipage}

\vspace{0.8em}

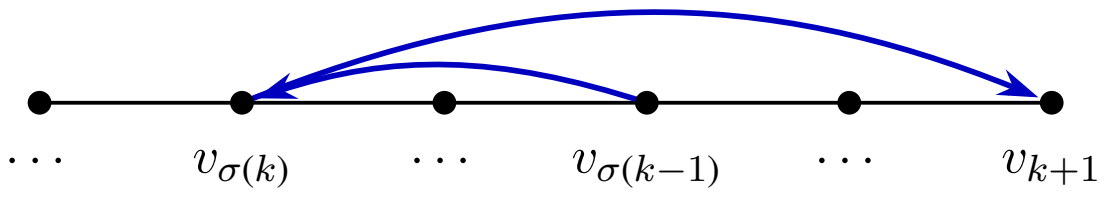
\begin{minipage}[t]{0.62\linewidth}
\centering
\resizebox{\linewidth}{!}{%
\begin{tikzpicture}[
 x=1.5cm,y=1cm,
  line cap=round,line join=round,
  >={Stealth[length=3mm,width=2mm]}
]
\foreach \j in {0,...,5}{
   \coordinate (V\j) at (\j,0); }
    \foreach \j in {0,...,4}{
    \pgfmathtruncatemacro{\next}{\j+1}
        \draw[black,thick] (V\j)--(V\next); }
    \draw[blue!75!black,very thick,->,shorten >=3pt]
   (V3) to[bend right=18] (V1);
 \draw[blue!75!black,very thick,->,shorten >=3pt]   (V1) to[bend left=22] (V5); \foreach \j in {0,...,5}{
        \fill[black] (V\j) circle (2.5pt);
    }
\node[below=6pt] at (V0) {$\cdots$};
 \node[below=6pt] at (V1) {$v_{\sigma(k)}$};
    \node[below=6pt] at (V2) {$\cdots$};
 \node[below=6pt] at (V3) {$v_{\sigma(k-1)}$}; \node[below=6pt] at (V4) {$\cdots$};
 \node[below=6pt] at (V5) {$v_{k+1}$};
\end{tikzpicture}%
}
\captionof*{figure}{Case 3: $i=k$ and $\sigma(k)<\sigma(k-1)<k+1$}
\end{minipage}

\end{minipage}
\vspace{0.5em}
\item $\sigma(i)$ is a valley if and only if one of the following patterns occurs:
\par\noindent
\begin{minipage}{\linewidth}
\centering
\begin{tikzpicture}[
 x=1.5cm,y=1cm,
    line cap=round,line join=round,
>={Stealth[length=3mm,width=2mm]}
]
\foreach \j in {0,...,5}{
   \coordinate (V\j) at (\j,0);
    }
 \foreach \j in {0,...,4}{    \pgfmathtruncatemacro{\next}{\j+1}
    \draw[black,thick] (V\j)--(V\next);
   }
    \draw[blue!75!black,very thick,->,shorten >=3pt]
     (V1) to[bend left=22] (V5);
   \draw[blue!75!black,very thick,->,shorten >=3pt]
     (V5) to[bend right=18] (V3);
  \foreach \j in {0,...,5}{
      \fill[black] (V\j) circle (2.5pt);
    }
 \node[below=6pt] at (V0) {$\cdots$};
    \node[below=6pt] at (V1) {$v_{\sigma(i-1)}$};
 \node[below=6pt] at (V2) {$\cdots$};
 \node[below=6pt] at (V3) {$v_{\sigma(i+1)}$};
    \node[below=6pt] at (V4) {$\cdots$};
    \node[below=6pt] at (V5) {$v_{\sigma(i)}$};
 \path[use as bounding box]
    (-0.5,-0.9) rectangle (5.5,1.2);
\end{tikzpicture}

\par
\captionof{figure}{Case 1: $\sigma(i-1)<\sigma(i+1)<\sigma(i)$.}

\medskip

\begin{tikzpicture}[
   x=1.5cm,y=1cm,
   line cap=round,line join=round,
  >={Stealth[length=3mm,width=2mm]}
]
 \foreach \j in {0,...,5}{
   \coordinate (V\j) at (\j,0);
 }
\foreach \j in {0,...,4}{
 \pgfmathtruncatemacro{\next}{\j+1}
     \draw[black,thick] (V\j)--(V\next);
    } \draw[blue!75!black,very thick,->,shorten >=3pt]
     (V3) to[bend left=22] (V5);
    \draw[blue!75!black,very thick,->,shorten >=3pt]
        (V5) to[bend right=18] (V1);
\foreach \j in {0,...,5}{
        \fill[black] (V\j) circle (2.5pt);
 }
    \node[below=6pt] at (V0) {$\cdots$};
    \node[below=6pt] at (V1) {$v_{\sigma(i+1)}$}; \node[below=6pt] at (V2) {$\cdots$};
    \node[below=6pt] at (V3) {$v_{\sigma(i-1)}$};  \node[below=6pt] at (V4) {$\cdots$};
 \node[below=6pt] at (V5) {$v_{\sigma(i)}$};
    \path[use as bounding box]  (-0.5,-0.9) rectangle (5.5,1.2);
\end{tikzpicture}

\par
\captionof{figure}{Case 2: $\sigma(i+1)<\sigma(i-1)<\sigma(i)$.}

\medskip

\begin{tikzpicture}[
  x=1.5cm,y=1cm,
line cap=round,line join=round,
 >={Stealth[length=3mm,width=2mm]}
]
\foreach \j in {0,...,5}{
  \coordinate (V\j) at (\j,0);
  }
 \foreach \j in {0,...,4}{    \pgfmathtruncatemacro{\next}{\j+1}
        \draw[black,thick] (V\j)--(V\next); }
    \draw[blue!75!black,very thick,->,shorten >=3pt]
    (V0)to[bend left=22] (V5);
  \draw[blue!75!black,very thick,->,shorten >=3pt]
    (V5) to[bend right=18] (V3);
    \foreach \j in {0,...,5}{
   \fill[black](V\j) circle (2.5pt);
    }
  \node[below=6pt] at (V0) {$v_0$};
  \node[below=6pt] at (V1) {$\cdots$};
    \node[below=6pt] at (V2) {$\cdots$};  \node[below=6pt] at (V3) {$v_{\sigma(2)}$};
    \node[below=6pt] at (V4) {$\cdots$};
 \node[below=6pt] at (V5) {$v_{\sigma(1)}$};
\path[use as bounding box]
    (-0.5,-0.9) rectangle (5.5,1.2);
\end{tikzpicture}
\par
\captionof{figure}{Case 3: $i=1$ and $0<\sigma(2)<\sigma(1)$.}
\end{minipage}
\vspace{0.5em}
\item $\sigma(i)$ is a ladder if and only if one of the following patterns occurs:
\par\noindent
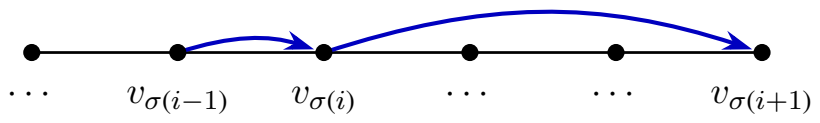
\begin{minipage}{\linewidth}
\centering
\begin{minipage}[t]{0.48\linewidth}
\centering
\resizebox{\linewidth}{!}{%
\begin{tikzpicture}[
 x=1.5cm,y=1cm,
line cap=round,line join=round,
 >={Stealth[length=3mm,width=2mm]}
]
\foreach \j in {0,...,5}{
  \coordinate (V\j) at (\j,0);
    }
    \foreach \j in {0,...,4}{ \pgfmathtruncatemacro{\next}{\j+1}
 \draw[black,thick] (V\j)--(V\next);
    }
    \draw[blue!75!black,very thick,->,shorten >=3pt]
    (V1) to[bend left=18] (V2);
    \draw[blue!75!black,very thick,->,shorten >=3pt]
   (V2) to[bend left=18] (V5);
    \foreach \j in {0,...,5}{
\fill[black] (V\j) circle (2.5pt);
    }
   \node[below=6pt] at (V0) {$\cdots$};
 \node[below=6pt] at (V1) {$v_{\sigma(i-1)}$};
\node[below=6pt] at (V2) {$v_{\sigma(i)}$};
  \node[below=6pt] at (V3) {$\cdots$};
   \node[below=6pt] at (V4) {$\cdots$};
 \node[below=6pt] at (V5) {$v_{\sigma(i+1)}$};
\path[use as bounding box]  (-0.5,-0.9) rectangle (5.5,1.2);
\end{tikzpicture}%
}
\captionof*{figure}{Case 1: $\sigma(i-1)=\sigma(i)-1<\sigma(i+1)$.}
\end{minipage}
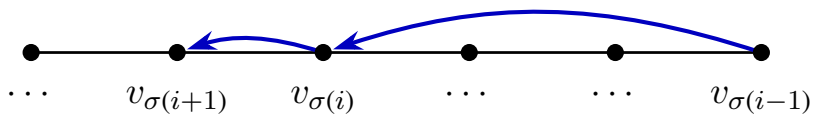
\hfill
\begin{minipage}[t]{0.48\linewidth}
\centering
\resizebox{\linewidth}{!}{%
\begin{tikzpicture}[  x=1.5cm,y=1cm,
  line cap=round,line join=round,
>={Stealth[length=3mm,width=2mm]}
]
    \foreach \j in {0,...,5}{  \coordinate (V\j) at (\j,0);
    }
    \foreach \j in {0,...,4}{ \pgfmathtruncatemacro{\next}{\j+1} \draw[black,thick] (V\j)--(V\next);
    }
    \draw[blue!75!black,very thick,->,shorten >=3pt]
   (V5) to[bend right=18] (V2);
    \draw[blue!75!black,very thick,->,shorten >=3pt]
 (V2) to[bend right=18] (V1);
    \foreach \j in {0,...,5}{   \fill[black] (V\j) circle (2.5pt);
}
 \node[below=6pt] at (V0) {$\cdots$};
\node[below=6pt] at (V1) {$v_{\sigma(i+1)}$};
    \node[below=6pt] at (V2) {$v_{\sigma(i)}$};\node[below=6pt] at (V3) {$\cdots$};
    \node[below=6pt] at (V4) {$\cdots$};
\node[below=6pt] at (V5) {$v_{\sigma(i-1)}$};
    \path[use as bounding box]
        (-0.5,-0.9) rectangle (5.5,1.2);
\end{tikzpicture}%
}
\captionof*{figure}{Case 2: $\sigma(i+1)=\sigma(i)-1<\sigma(i-1)$.}
\end{minipage}
\end{minipage}
\vspace{0.5em}
\item $\sigma(i)$ is a slope if and only if one of the following patterns occurs:

\par\noindent
\begin{minipage}{\linewidth}
\centering

\begin{tikzpicture}[
  x=1.5cm,y=1cm,
  line cap=round,line join=round,
  >={Stealth[length=3mm,width=2mm]}
]
 \foreach \j in {0,...,5}{
     \coordinate (V\j) at (\j,0);
    }
 \foreach \j in {0,...,4}{
      \pgfmathtruncatemacro{\next}{\j+1}
      \draw[black,thick] (V\j)--(V\next);
  }

 \draw[blue!75!black,very thick,->,shorten >=3pt]
        (V1) to[bend left=18] (V3);
 \draw[blue!75!black,very thick,->,shorten >=3pt]
      (V3) to[bend left=18] (V5);

 \foreach \j in {0,...,5}{
        \fill[black] (V\j) circle (2.5pt);
    }
    \node[below=6pt] at (V0) {$\cdots$};
 \node[below=6pt] at (V1) {$v_{\sigma(i-1)}$};
    \node[below=6pt] at (V2) {$\cdots$};
  \node[below=6pt] at (V3) {$v_{\sigma(i)}$};  \node[below=6pt] at (V4) {$\cdots$};
    \node[below=6pt] at (V5) {$v_{\sigma(i+1)}$};
  \path[use as bounding box]
      (-0.5,-0.9) rectangle (5.5,1.2);
\end{tikzpicture}

\par
\captionof{figure}{
Case 1: $\sigma(i-1)\leqslant\sigma(i)-2<\sigma(i+1)-1$.
}

\medskip

\begin{tikzpicture}[
 x=1.5cm,y=1cm,
  line cap=round,line join=round,
    >={Stealth[length=3mm,width=2mm]}
] \foreach \j in {0,...,5}{
        \coordinate (V\j) at (\j,0);
    }
\foreach \j in {0,...,4}{
        \pgfmathtruncatemacro{\next}{\j+1}
   \draw[black,thick] (V\j)--(V\next);
    }
  \draw[blue!75!black,very thick,->,shorten >=3pt]
        (V5) to[bend right=18] (V3);
    \draw[blue!75!black,very thick,->,shorten >=3pt]
      (V3) to[bend right=18] (V1);

    \foreach \j in {0,...,5}{
     \fill[black] (V\j) circle (2.5pt);
    }
\node[below=6pt] at (V0) {$\cdots$};
    \node[below=6pt] at (V1) {$v_{\sigma(i+1)}$};
\node[below=6pt] at (V2) {$\cdots$};
    \node[below=6pt] at (V3) {$v_{\sigma(i)}$};
 \node[below=6pt] at (V4) {$\cdots$};
 \node[below=6pt] at (V5) {$v_{\sigma(i-1)}$};

 \path[use as bounding box]
      (-0.5,-0.9) rectangle (5.5,1.2);
\end{tikzpicture}
\par
\captionof{figure}{Case 2: $\sigma(i+1)\leqslant\sigma(i)-2<\sigma(i-1)-1$.}

\end{minipage}
Note that $\sigma(i)$ is a slope if and only if $v_{\sigma(i)}$ is the right vertex of exactly one blue edge of minimal length $2$.
\end{itemize}
\end{proposition}
\begin{proof}
Let $i\in\llbracket 1,k\rrbracket$. By definition of $G_\sigma$, the only blue edges incident to the vertex $v_{\sigma(i)}$ are $T_i=(\sigma(i-1),\sigma(i))$ and $T_{i+1}=(\sigma(i),\sigma(i+1))$. By definition of $\mathcal{T}_{\sigma(i)}$, we have
$$
T_i\in\mathcal{T}_{\sigma(i)}\iff \sigma(i-1)<\sigma(i)~\text{and}~T_{i+1}\in\mathcal{T}_{\sigma(i)}\iff \sigma(i+1)<\sigma(i).
$$
We distinguish the following four cases:
\begin{itemize}
\item Case 1: peak. The index $\sigma(i)$ is a peak if and only if $\sigma(i)<\min(\sigma(i-1),\sigma(i+1))$, which is equivalent to $\mathcal{T}_{\sigma(i)}=\emptyset$. Hence, $v_{\sigma(i)}$ is the left vertex of $T_i,T_{i+1}$. As $\sigma(i-1)\neq\sigma(i+1)$, there are two alternatives: $\sigma(i)<\sigma(i-1)<\sigma(i+1)$ and $\sigma(i)<\sigma(i+1)<\sigma(i-1)$.

Remark that, as $\sigma(0)=0$, the index $\sigma(1)$ cannot be a peak, and, if $i=k$, then the condition $\sigma(k+1)=k+1$ implies that only the first alternative can occur.
\vspace{0.5em}
\item Case 2: valley. By definition, the index $\sigma(i)$ is a valley if and only if $\sigma(i)>\max(\sigma(i-1),\sigma(i+1))$, which is equivalent to $r(T_i)=r(T_{i+1})=\sigma(i)$, i.e. $\mathcal{T}_{\sigma(i)}=\{T_i,T_{i+1}\}$. Hence we get two configurations : $\sigma(i-1)<\sigma(i+1)<\sigma(i)$ and $\sigma(i+1)<\sigma(i-1)<\sigma(i)$. If $i=1$, as $\sigma(0)=0$, only the first configuration can occur. Note that $\sigma(k)$ cannot be a valley.
\vspace{0.5em}
\item Case 3: ladder. By definition, $\sigma(i)$ is a ladder index if and only if it is not a valley index and if $\sigma(i)-1\in\{\sigma(i-1),\sigma(i+1)\}$. Suppose that $\sigma(i-1)=\sigma(i)-1$. As $\sigma(i)$ is not a valley, we have necessarily $\sigma(i-1)=\sigma(i)-1<\sigma(i)<\sigma(i+1)$, hence $\mathcal{T}_{\sigma(i)}=\{T_i\}$ and $\lvert T_i\rvert=1$. In an analogous way, if $\sigma(i+1)=\sigma(i)-1$, then $\sigma(i+1)=\sigma(i)-1<\sigma(i)<\sigma(i-1)$, hence $\mathcal{T}_{\sigma(i)}=\{T_{i+1}\}$ and $\lvert T_{i+1}\rvert=1$. Conversely, let us assume that $v_{\sigma(i)}$ is the right vertex of a unique blue edge $T$ of length $1$. As $r(T)=\sigma(i)$, we have $\ell(T)=r(T)-\lvert T\rvert=\sigma(i)-1$. But $T\in\{T_i,T_{i+1}\}$, if $\sigma(i)-1\in\{\sigma(i-1),\sigma(i+1)\}$. Moreover, as $\mathcal{T}_{\sigma(i)}$ is a singleton, $\sigma(i)$ cannot be a valley, hence $\sigma(i)$ is a ladder.
\vspace{0.5em}
\item Case 4: slope. By definition, $\sigma(i)$ is a slope if it is neither a peak nor a valley nor a ladder. These conditions are equivalent to $\mathcal{T}_{\sigma(i)}$ being a singleton $\{T\}$ with $\lvert T\rvert\geqslant 2$. We have two cases. If $T=T_i$, then $\sigma(i)-\sigma(i-1)\geqslant 2$. Moreover, as $T_{i+1}\notin \mathcal{T}_{\sigma(i)}$, we have $\sigma(i+1)>\sigma(i)$, so $\sigma(i-1)\leqslant\sigma(i)-2
<\sigma(i)<\sigma(i+1)$, which is the first configuration. If $T=T_{i+1}$, then the same reasoning gives $\sigma(i+1)\leqslant\sigma(i)-2
<\sigma(i)<\sigma(i-1)$, which is the second configuration. 
\end{itemize}
\end{proof}

\medskip

We recall here the different cases of the algorithm presented in \cite{ESY08}.
\begin{center}
\resizebox{\textwidth}{!}{
\renewcommand{\arraystretch}{1.8}
\small
\begin{tabular}{|c|c|c|c|c|}
\hline
Case
& Integrated momenta
& $I^{(i)}$
& Cost \\
\hline
Peak
&$\emptyset$& $I^{(i-1)}$
& $\eta^{-1}$ \\
\hline
Ladder ($\tau$ times)
& $p_{c(i)},\ldots,p_{c(i+\tau-1)}$
& $I^{(i-1)}\setminus \{c(i),\ldots,c(i+\tau-1)\}$& $\lambda^{-2\tau}$\\
\hline
Uncovered slope
& $p_{c(i)}$& $I^{(i-1)}\setminus\{c(i)\}$
& $C\eta^{-1}\zeta^{d-2}\lvert\log(\eta)\rvert$ \\
\hline
Covered slope
& $p_{c(i)}$
&$I^{(i-1)}\setminus\{c(i)\}$
& $C\eta^{-1/2}\zeta^{d-3}\lvert\log(\eta)\rvert^2$ \\
\hline
Valley
&$p_{c(i)},p_{\widetilde{c}(i)}$
&$I^{(i-1)}\setminus
  \{c(i),\widetilde{c}(i)\}$
&  $C\eta^{-1/2}\zeta^{2d-5}\lvert\log(\eta)\rvert^3$ \\
\hline

$i=k+1$
& Last momentum
&$\emptyset$
& $C\lambda^{2k}\zeta^d\lvert\log(\eta)\rvert^2$ \\
\hline
\end{tabular}
}
\end{center}
It should be noted that only the “covered slope,” “valley,” and “last case” scenarios result in gains in estimated values; all others result in losses. This motivates the following theorem.
\begin{theorem}
\label{thm5.9}
Let $\sigma\in\mathfrak{S}_k$. The Erd\H{o}s-Salmhofer-Yau algorithm can be processed on $G_\sigma$ by traversing the black edges in the increasing order of their indexes. At each step $i$, we remove the black edge $e_i$ and all the blue edges whose right vertex is $v_i$. Among the steps of the algorithm, the ones which provide a gain in $\lambda$ are characterised by the two following configurations:
\begin{itemize}
\item Configuration I: the vertex $v_i$ is the right vertex of a unique blue edge $T_{c(i)}$ such that $\lvert T_{c(i)}\rvert\geqslant 2$. Moreover, $i^+$ exists and the black edge $e_i$ is covered by $T_{c(i^+)}$.
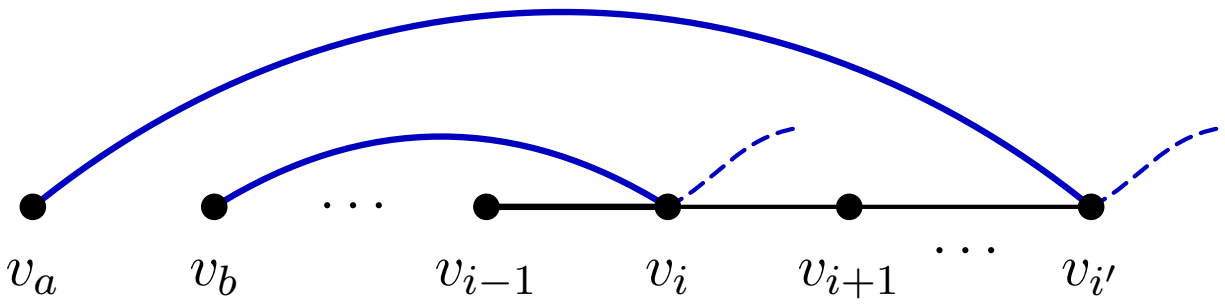
\begin{figure}[h]
\centering
\begin{tikzpicture}[
    x=1cm,
    y=1cm,
    line cap=round,
    line join=round
]
\coordinate (Va)  at (0,0);
\coordinate (Vb)  at (1.2,0);
\coordinate (Vhm) at (3,0);\coordinate (Vh)  at (4.2,0);
\coordinate (Vhp) at (5.4,0);
\coordinate (VhP) at (7,0);
\draw[black,thick](Vhm)--(Vh)--(Vhp)--(VhP);
\node at (2.15,0) {$\cdots$};
\node[below=2pt] at (6.2,0) {$\cdots$};
\draw[black,very thick]
(Vhm)--(Vh);\draw[blue!75!black,very thick]
  (Vb) to[bend left=32] (Vh);
\draw[blue!75!black,very thick]
 (Va) to[bend left=39] (VhP);
\draw[blue!75!black,thick,densely dashed]
 (Vh) to[out=28,in=190] ++(0.85,0.52);
\draw[blue!75!black,thick,densely dashed]
    (VhP) to[out=28,in=190] ++(0.85,0.52);
\foreach \P in {Va,Vb,Vhm,Vh,Vhp,VhP}{
    \fill[black] (\P) circle (2.5pt);
}\node[below=6pt] at (Va)  {$v_a$};
\node[below=6pt] at (Vb) {$v_b$};
\node[below=6pt] at (Vhm){$v_{i-1}$};
\node[below=6pt] at (Vh) {$v_i$};
\node[below=6pt] at (Vhp){$v_{i+1}$};
\node[below=6pt] at (VhP) {$v_{i'}$};
\path[use as bounding box]
  (-0.4,-0.9) rectangle (8.1,2.7);\end{tikzpicture}
  \caption{Configuration I}
\end{figure}
\item Configuration II: the vertex $v_i$ is the right vertex of two blue edges $T_{c(i)}$ and $T_{\widetilde{c}(i)}$
\begin{figure}[h]
\centering
\begin{tikzpicture}[
  x=1cm,
    y=1cm,
 line cap=round,
 line join=round
]\coordinate (Va)  at (0,0);
\coordinate (Vb)  at (1.6,0);
\coordinate (Vhm) at (4.6,0);
\coordinate (Vh)  at (6.3,0);
\node at (3,0) {$\cdots$};
\draw[black,thick]
   (Vhm)--(Vh);
\draw[blue!75!black,very thick]
 (Va) to[bend left=42] (Vh);
\draw[blue!75!black,very thick]
 (Vb) to[bend left=30] (Vh);
\foreach \P in {Va,Vb,Vhm,Vh}{
   \fill[black] (\P) circle (2.5pt);
}\node[below=6pt] at (Va)  {$v_a$};
\node[below=6pt] at (Vb) {$v_b$};
\node[below=6pt] at (Vhm) {$v_{i-1}$};
\node[below=6pt] at (Vh)  {$v_i$};
\path[use as bounding box]
    (-0.4,-0.9) rectangle (6.8,2.7);
\end{tikzpicture}
\caption{Configuration II}
\end{figure}
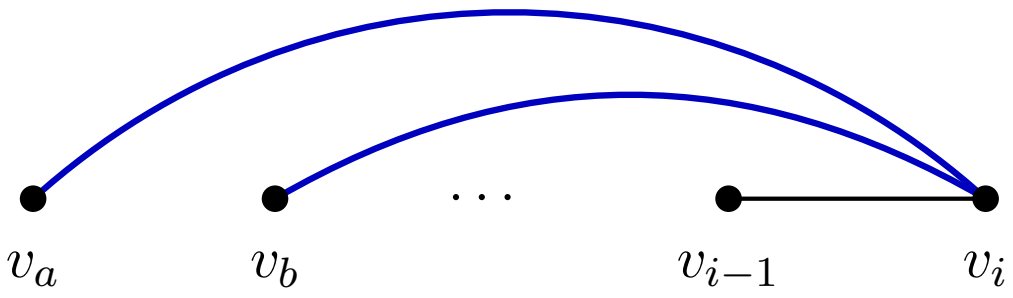
\end{itemize}
Moreover, if $N_1(G_\sigma),N_2(G_\sigma)$ are respectively the numbers of occurrences of configurations I and II, then
$$
N_1(G_\sigma)+N_2(G_\sigma)\geqslant \dfrac{1}{3}\deg(\sigma)
$$
and
$$
E(M(\sigma))
\leqslant C\lambda^{
N_1(G_\sigma)+N_2(G_\sigma)
-\left(1+\frac{3}{2}d\right)\kappa\deg(\sigma)
-O(\delta)\deg(\sigma)}
\lvert\log(\eta)\rvert^2
$$
\end{theorem}
\begin{proof}
By construction of the bicolour graph, the momentum associated to the black edge $e_i$ is given by
$$
\widetilde{p}_i=\sum_{\underset{\text{such that}~T_j~\text{covers}~e_i~}{T_j\in E_{\text{blue}}}}\varepsilon_jp_j+\widetilde{u}_i
$$
where $\varepsilon_j=\mathrm{sgn}(\sigma(j)-\sigma(j-1))$. In particular, we have
$$
M_{ij}(\sigma)\neq 0\iff e_i\in C(T_j).
$$
Suppose that the black edges $e_1,\ldots,e_{i-1}$ have been already removed. Thanks to Proposition \ref{prop4.2}, we integrate the momentum $p_j$ if and only if $M_{ij}\neq 0$ and $\forall i'>i, \, M_{i'j}=0$, which is equivalent to requiring that $T_j$ covers $e_i$ but not $e_{i+1},\ldots,e_{k+1}$.

This last condition is equivalent to $r(T_j)=i$. Hence, the momenta which can be integrated at step $i$ are precisely those which are associated to the edges of $\mathcal{T}_i$. If $\left(E^{(i)}_{\text{black}},E^{(i)}_{\text{blue}}\right)$ are the remaining black and blue edges after performing step $i$, we have
$$
E^{(i)}_{\text{black}}=E^{(i-1)}_{\text{black}}\setminus\{e_i\}~\text{and}~E^{(i)}_{\text{blue}}=E^{(i-1)}_{\text{blue}}\setminus\mathcal{T}_i.
$$
Note that $\lvert\mathcal{T}_i\rvert\in\{0,1,2\}$.
We now determine the analytic cost of each cutting operation.
\begin{itemize}
\item Case 1: no blue edge ends at $v_i$, i.e. $\mathcal{T}_i=\emptyset$. No momentum can be integrated, so we apply the estimate \eqref{eq:E1}, with a cost $\eta^{-1}$.
\vspace{0.5em}
\item Case 2: there is a unique blue edge of length $1$ which ends at $v_i$, i.e. $\mathcal{T}_i=\{T_{c(i)}\}$ and $\lvert T_{c(i)}\rvert=1$. More generally, suppose that $i$ is the first index of a maximal sequence of $\tau$ consecutive vertices verifying this property. We successively apply \eqref{eq:E8} and remove the black edges $e_i,\ldots,e_{i+\tau-1}$ and the blue edges $T_{c(i)},\ldots,T_{c(i+\tau-1)}$. The total cost of this operation is $\lambda^{-2\tau}$.
\vspace{0.5em}
\item Case 3: there is a unique blue edge of length greater than or equal to $2$ ending at $v_i$, i.e. $\mathcal{T}_i=\{T_{c(i)}\}$ and $\lvert T_{c(i)}\rvert\geqslant 2$. We can write
$$
\widetilde{p}_i=\pm p_{c(i)}+q_i
$$
with $$q_i=\sum\limits_{\underset{\text{such that}~T_j~\text{covers}~e_i}{T_j\neq T_{c(i)}}}\varepsilon_jp_j+\widetilde{u}_i.$$ By Proposition \ref{prop4.2}, integrating the momentum $p_{c(i)}$ using \eqref{eq:E4} produces a singularity $\dfrac{1}{\lVert q_i\rVert_\star}$. We have to ensure that this singularity will be eliminated at a further step of the algorithm: the next encounter of a vertex in $\mathcal{H}$.

If $i^+$ exists and $T_{c(i^+)}$ covers $e_i$, then $$q_i=\pm p_{c(i^+)}+r_i$$ where $r_i$ does not depend on $p_{c(i^+)}$. This corresponds to configuration I. Hence, the produced singularity will be removed at step $i^+$. If there was no singularity before step $i$, the estimate \eqref{eq:E4} provides
$$
\int_{B(0,\zeta)}
R_\alpha(p_{c(i)})
R_\beta(\pm p_{c(i)}+q_i)\dd p_{c(i)}\leqslant
C\frac{\zeta^{d-3}\lvert \log(\eta)\rvert^2}
{\lVert q_i\rVert_\star}.
$$
If there were a singularity, the estimate \eqref{eq:E5} allows us to remove it and replace it by a new singularity, at a cost $$C\eta^{-1/2}
\dfrac{\zeta^{d-3}\lvert\log(\eta)\rvert^2}
{\lVert q_i\rVert_\star}.$$ In both cases, we remove $e_i$ and $T_{c(i)}$, at a cost $$C\eta^{-\frac{1}{2}}\zeta^{d-3}\lvert\log(\eta)\rvert^2,$$ with a remaining singularity $\dfrac{1}{{\lVert q_i\rVert_\star}}$.

If $i^+$ does not exist or $T_{c(i^+)}$ does not cover $e_i$, we apply the estimate \eqref{eq:E1} to the propagator associated to $e_i$, then we integrate $p_{c(i)}$ using \eqref{eq:E2} or \eqref{eq:E3}, depending on whether or not a singularity is present. We remove $e_i$ and $T_{c(i)}$, at a cost $\eta^{-1}\zeta^{d-2}\lvert\log(\eta)\rvert$, without a remaining singularity.
\vspace{0.5em}
\item Case 4: two blue edges end at $v_i$, i.e. $\mathcal{T}_i=\{T_{c(i)},T_{\widetilde{c}(i)}\}$. Up to a sign, we have $$\widetilde{p}_i=p_{c(i)}-p_{\widetilde{c}(i)}+q_i$$ where $q_i$ does not depend on $p_{c(i)},p_{\widetilde{c}(i)}$. If there is no singularity, we apply \eqref{eq:E6} and, if there is one singularity, we apply \eqref{eq:E8}. In both cases, the gain is $C\eta^{-\frac{1}{2}}\zeta^{2d-5}\lvert\log(\eta)\rvert^3$, and no singularity has been created. It is precisely the configuration II.
\vspace{0.5em}
\item Case 5: only one black edge and one blue edge remain, and there is no singularity. We integrate with respect to $\alpha,\beta$, which gives a term $\lambda^{2k}\zeta^d\lvert\log(\eta)\rvert^2$.
\end{itemize}

To ensure that the workflow of the algorithm is correct, we have to check that, at each step, at most one singularity has to be controlled. The property is obvious at the first step. Suppose that the property is true at step $i-1$. The operations of cases 1 and 2 cannot create any new singularity. A new singularity can occur if configuration I occurs, and in this case it is of the form $$\dfrac{1}{\lVert p_{c(i^+)}+r_i\rVert_\star}.$$ The operations applied between steps $i$ and $i^+$ do not change this singularity. At the step $i^+$, the momentum $p_{c(i^+)}$ is integrated, and the singularity is eliminated using \eqref{eq:E3} or \eqref{eq:E7}, or is replaced by another singularity using \eqref{eq:E5}.

Thus, the condition that the fundamental cycles intersect in configuration (I) ensures the controlled propagation of singularities, whilst configuration (II) allows them to be eliminated without generating new ones.

\medskip

We now show that $N_1(G_\sigma)+N_2(G_\sigma)\geqslant \dfrac{1}{3}\deg(\sigma)$. We introduce the following set of indexes
$$
\begin{aligned}
A_0&=\{i\in\llbracket 1,k\rrbracket,\lvert \mathcal{T}_i\rvert=0\}\\
A_1&=\{i\in\llbracket 1,k\rrbracket,\mathcal{T}_i=\{T\},\
\lvert T\rvert=1\}\\
A_2&=\{i\in \llbracket 1,k\rrbracket,\mathcal{T}_i=\{T\},\
\lvert T\rvert\geqslant2\}\\
A_3&=\{i\in \llbracket 1,k\rrbracket,\lvert \mathcal{T}_i\rvert=2\}
\end{aligned}
$$
and we set $A_2^+=\{i\in A_1,i^+~\text{exists}~\text{and}~e_i\in C(T_{c(i^+)})\}$. Hence, we have
$$
N_1(G_\sigma)=\lvert A_2^+\rvert~\text{and}~N_2(G_\sigma)=\lvert A_3\rvert.
$$
Moreover, we have the following equality by counting the blue edges: $$\lvert A_1\rvert+\lvert A_2\rvert+2\lvert A_3\rvert=k,$$ and, as $(A_0,A_1,A_2,A_3)$ is a partition of $\llbracket 1,k\rrbracket$, we have $$\lvert A_0\rvert+\lvert A_1\rvert+\lvert A_2\rvert+\lvert A_3\rvert=k.$$ Subtracting these equalities gives
$$
\lvert A_0\rvert=\lvert A_3\rvert,
$$
hence $$\deg(\sigma)=k=\lvert A_1\rvert=2\lvert A_3\rvert+\lvert A_2^+\rvert+\lvert A_2\setminus A_2^+\rvert.$$

Let us show that $\lvert A_2\setminus A_2^+\rvert\leqslant \lvert A_0\rvert$. Let $i\in A_2\setminus A_2^+$ be such that $i^+$ exists. By definition, every blue edge ending at $v_{i^+}$ has a left vertex in $\{v_i,\ldots,v_{i^+-1}\}$. Assume, for the sake of contradiction, that $A_0\cap \rrbracket i,i^+\rrbracket=\emptyset$. By the definition of $i^+$, every vertex between $v_i$ and $v_{i^+}$ is the right vertex of a unique blue edge of length $1$, so $v_i,\ldots,v_{i^+-1}$ are linked by a chain of blue edges of length $1$. Each of the vertices $v_i,\ldots,v_{i^+-2}$ belongs to two blue edges, hence there is no blue edge  of length at least $2$ whose left vertex belongs to $v_i,\ldots,v_{i^+-2}$ and the right vertex is $v_{i^+}$. This contradicts the fact that $i^+\in \mathcal{H}$. Hence, for all $i\in A_2\setminus A_2^+\setminus\{\max(\mathcal{H})\}$, we have $A_0\cap \rrbracket i,i^+\rrbracket\neq\emptyset$. Suppose that $\max(\mathcal{H})$ belongs to $A_2\setminus A_2^+$. Then there is at least one element of $A_0$ strictly less than $\min(\mathcal{H})$. Otherwise, all the vertices $v_1,\ldots,v_{\min(\mathcal{H})-1}$ would be connected to their immediate predecessors by blue edges of length $1$. The vertices $v_0,\ldots,v_{\min(\mathcal{H})-1}$ could not belong to any other blue edge, which contradicts $\min(\mathcal{H})\in\mathcal{H}$. The previous reasoning shows that $\lvert A_2\setminus A_2^+\rvert\leqslant\lvert A_0\rvert$, so
$$
\deg(\sigma)\leqslant 3\lvert A_3\rvert+\lvert A_2^+\rvert\leqslant 3(N_1(G_\sigma)+N_2(G_\sigma)).
$$
Taking the product of the estimates, we have
$$
E(M(\sigma))
\leqslant
C^{\deg(\sigma)+1}\lambda^{2k-2\lvert A_1\rvert}\eta^{-\lvert A_0\rvert-\lvert A_2\setminus A_2^+\rvert
-\frac{1}{2}(\lvert A_2^+\rvert+\lvert A_3\rvert)}\zeta^{d(\deg(\sigma)+1)}\lvert\log(\eta)\rvert^2
$$
where $C$ is a constant. The previous inequality can be rewritten, using $\eta=\lambda^{2+\kappa}$ and $\zeta=\lambda^{-\kappa-3\delta}$
$$
\begin{aligned}
&E(M(\sigma))\\
\leqslant&
C^{\deg(\sigma)+1}
\lambda^{2\deg(\sigma)-
(1+\frac{\kappa}{2})
(3\lvert A_3\rvert+\lvert A_2^+\rvert+2\lvert A_2\setminus A_2^+\rvert)}\lambda^{-d(\kappa+3\delta)(\deg(\sigma)+1)}
\lvert \log(\eta)\rvert^2.
\end{aligned}
$$
Recalling that $\deg(\sigma)=2\lvert A_3\rvert+\lvert A_2\rvert$
$$
\begin{aligned}
&E(M(\sigma))\\
\leqslant&
C^{\deg(\sigma)+1}\lambda^{
\left(1+\frac{\kappa}{2}\right)
(N_1(G_\sigma)+N_2(G_\sigma))
-\kappa\deg(\sigma)
-d(\kappa+3\delta)(\deg(\sigma)+1)
}\lvert\log(\eta)\rvert^2.
\end{aligned}
$$
Moreover, as $\sigma\neq\mathrm{Id}$, $\deg(\sigma)+1\leqslant\dfrac{3}{2}\deg(\sigma)$, hence
$$
E(M(\sigma))
\leqslant C^{\deg(\sigma)+1}
\lambda^{
N_1(G_\sigma)+N_2(G_\sigma)
-\left(1+\frac{3}{2}d\right)\kappa\deg(\sigma)
-\frac92d\delta\deg(\sigma)}
\lvert\log(\eta)\rvert^2,
$$
so, as, when $\lambda$ goes to $0$, $C\leqslant\lambda^{-\delta}$, so we conclude by absorbing the constant $C$ in an $O(\delta)$ term.
\end{proof}

In \cite[Section 10.3]{ESY08}, the authors manage to count the number of encountered cases, and so they deduce the final estimate
$$
E(M(\sigma))
\leqslant
C\left(
\lambda^{
\frac{1}{3}-
\left(1+\frac{3}{2}d\right)\kappa-
O(\delta)}
\right)^{\deg(\sigma)}
\lvert\log(\eta)\rvert^2
$$
Let us get back to the example $\sigma=(2\,4\,1\,3)$. The algorithm in \cite{ESY08} gives
\begin{center}
\resizebox{\textwidth}{!}{
\renewcommand{\arraystretch}{1.8}
\small
\begin{tabular}{|c|c|c|c|c|c|}
\hline
$i$ & Case & Integrated momenta
& $I^{(i)}$ & Cost \\
\hline
$1$ & Peak & -
& $\{1,2,3,4,5\}$ &  $\eta^{-1}$\\
\hline
$2$ & Covered slope & $p_1$
& $\{2,3,4,5\}$ 
& $C\zeta^{d-3}\lvert\log(\eta)\rvert^2$\\
\hline
$3$ & Covered slope & $p_4$
& $\{2,3,5\}$ 
& $C\eta^{-1/2}\zeta^{d-3}\lvert\log(\eta)\rvert^2$\\
\hline
$4$ & Valley & $p_2,p_3$
& $\{5\}$ 
& $C\eta^{-1/2}\zeta^{2d-5}\lvert\log(\eta)\rvert^3$\\
\hline
$5$ & Last line & $p_5$
& $\emptyset$ 
& $C\zeta^d\lvert\log(\eta)\rvert^2$\\
\hline
\end{tabular}
}
\end{center}
So, by taking the product
$$
E(M(\sigma))\leqslant C\lambda^8\eta^{-2}\zeta^{5d-11}\lvert\log(\eta)\rvert^9,
$$
which corresponds to what was found earlier. We can provide a diagrammatic representation of the algorithm as applied to this example.
\begin{figure}[ht]
\centering
\begin{minipage}[t]{0.48\textwidth}
\centering
Step 1

\begin{tikzpicture}[x=0.75cm,y=0.75cm,line cap=round]
\foreach \j in {0,...,5}{
\coordinate (T\j) at (\j,2.5);
 \coordinate (B\j) at (\j,0);
}
\foreach \j/\s in {0/0,1/2,2/4,3/1,4/3,5/5}{
\draw[blue!55,thin] (T\j)--(B\s);
}
\foreach \j in {1,...,5}{
\pgfmathtruncatemacro{\prev}{\j-1}
 \draw[black,very thick] (T\prev)--(T\j);
\node[above=5pt] at (\j-.5,2.5) {$p_{\j}$};
}
\draw[orange!85!black,very thick,densely dashed] (B0)--(B1);

\foreach \j in {2,...,5}{
\pgfmathtruncatemacro{\prev}{\j-1}
 \draw[black,very thick] (B\prev)--(B\j);
}
\foreach \j in {1,...,5}{
  \node[below=5pt] at (\j-.5,0) {$\widetilde p_{\j}$};
}
\foreach \j in {0,...,5}{
 \fill (T\j) circle (1.6pt);
\fill (B\j) circle (1.6pt);
}

\end{tikzpicture}

\end{minipage}
\hfill
\begin{minipage}[t]{0.48\textwidth}
\centering
Step 2

\begin{tikzpicture}[x=0.75cm,y=0.75cm,line cap=round]
\foreach \j in {0,...,5}{
\coordinate (T\j) at (\j,2.5);
 \coordinate (B\j) at (\j,0);
}
\foreach \j/\s in {0/0,1/2,2/4,3/1,4/3,5/5}{
 \draw[blue!55,thin] (T\j)--(B\s);
}
\draw[orange!85!black,very thick,densely dashed] (T0)--(T1);
\foreach \j in {2,...,5}{
\pgfmathtruncatemacro{\prev}{\j-1}
 \draw[black,very thick] (T\prev)--(T\j);
}

\draw[gray!65,thick,densely dashed] (B0)--(B1);
\draw[orange!85!black,very thick,densely dashed] (B1)--(B2);
\foreach \j in {3,...,5}{
  \pgfmathtruncatemacro{\prev}{\j-1}
  \draw[black,very thick] (B\prev)--(B\j);
}
\foreach \j in {1,...,5}{
  \node[above=5pt] at (\j-.5,2.5) {$p_{\j}$};
  \node[below=5pt] at (\j-.5,0) {$\widetilde p_{\j}$};
}
\foreach \j in {0,...,5}{
 \fill (T\j) circle (1.6pt);
\fill (B\j) circle (1.6pt);
}

\end{tikzpicture}

\end{minipage}

\vspace{0.2cm}

\begin{minipage}[t]{0.48\textwidth}
\centering
Step 3

\begin{tikzpicture}[x=0.75cm,y=0.75cm,line cap=round]
\foreach \j in {0,...,5}{
\coordinate (T\j) at (\j,2.5);
 \coordinate (B\j) at (\j,0);
}
\foreach \j/\s in {0/0,1/2,2/4,3/1,4/3,5/5}{
 \draw[blue!55,thin] (T\j)--(B\s);
}\draw[gray!65,thick,densely dashed] (T0)--(T1);
\draw[black,very thick] (T1)--(T2);
\draw[black,very thick] (T2)--(T3);
\draw[orange!85!black,very thick,densely dashed] (T3)--(T4);
\draw[black,very thick] (T4)--(T5);\draw[gray!65,thick,densely dashed] (B0)--(B1);
\draw[gray!65,thick,densely dashed] (B1)--(B2);
\draw[orange!85!black,very thick,densely dashed] (B2)--(B3);
\draw[black,very thick] (B3)--(B4);
\draw[black,very thick] (B4)--(B5);
\foreach \j in {1,...,5}{
\node[above=5pt] at (\j-.5,2.5) {$p_{\j}$};
 \node[below=5pt] at (\j-.5,0) {$\widetilde p_{\j}$};
}
\foreach \j in {0,...,5}{
\fill (T\j) circle (1.6pt);
 \fill (B\j) circle (1.6pt);
}
\end{tikzpicture}

\end{minipage}
\hfill
\begin{minipage}[t]{0.48\textwidth}
\centering
Step 4

\begin{tikzpicture}[x=0.75cm,y=0.75cm,line cap=round]
\foreach \j in {0,...,5}{
 \coordinate (T\j) at (\j,2.5);
\coordinate (B\j) at (\j,0);
}
\foreach \j/\s in {0/0,1/2,2/4,3/1,4/3,5/5}{
  \draw[blue!55,thin] (T\j)--(B\s);
}
\draw[gray!65,thick,densely dashed] (T0)--(T1);
\draw[gray!65,thick,densely dashed] (T3)--(T4);\draw[orange!85!black,very thick,densely dashed] (T1)--(T2);
\draw[orange!85!black,very thick,densely dashed] (T2)--(T3);

\draw[black,very thick] (T4)--(T5);

\foreach \j in {1,...,3}{
  \pgfmathtruncatemacro{\prev}{\j-1}
  \draw[gray!65,thick,densely dashed] (B\prev)--(B\j);
}

\draw[orange!85!black,very thick,densely dashed] (B3)--(B4);
\draw[black,very thick] (B4)--(B5);
\foreach \j in {1,...,5}{
  \node[above=5pt] at (\j-.5,2.5) {$p_{\j}$};
  \node[below=5pt] at (\j-.5,0) {$\widetilde p_{\j}$};
}
\foreach \j in {0,...,5}{
\fill (T\j) circle (1.6pt);
 \fill (B\j) circle (1.6pt);
}

\end{tikzpicture}

\end{minipage}

\vspace{0.2cm}

\begin{minipage}[t]{0.48\textwidth}
\centering
Step 5

\begin{tikzpicture}[x=0.75cm,y=0.75cm,line cap=round]
\foreach \j in {0,...,5}{
\coordinate (T\j) at (\j,2.5);
 \coordinate (B\j) at (\j,0);
}
\foreach \j/\s in {0/0,1/2,2/4,3/1,4/3,5/5}{
\draw[blue!55,thin] (T\j)--(B\s);
}
\foreach \j in {1,...,4}{
 \pgfmathtruncatemacro{\prev}{\j-1}
\draw[gray!65,thick,densely dashed] (T\prev)--(T\j);
}
\draw[orange!85!black,very thick,densely dashed] (T4)--(T5);
\foreach \j in {1,...,4}{
\pgfmathtruncatemacro{\prev}{\j-1}
\draw[gray!65,thick,densely dashed] (B\prev)--(B\j);
}
\draw[orange!85!black,very thick,densely dashed] (B4)--(B5);
\foreach \j in {1,...,5}{
 \node[above=5pt] at (\j-.5,2.5) {$p_{\j}$};
\node[below=5pt] at (\j-.5,0) {$\widetilde p_{\j}$};
}
\foreach \j in {0,...,5}{
\fill (T\j) circle (1.6pt); \fill (B\j) circle (1.6pt);
}
\end{tikzpicture}
\end{minipage}
\caption{Algorithm flowchart for the permutation $\sigma=(2\,4\,1\,3)$.}
\end{figure}
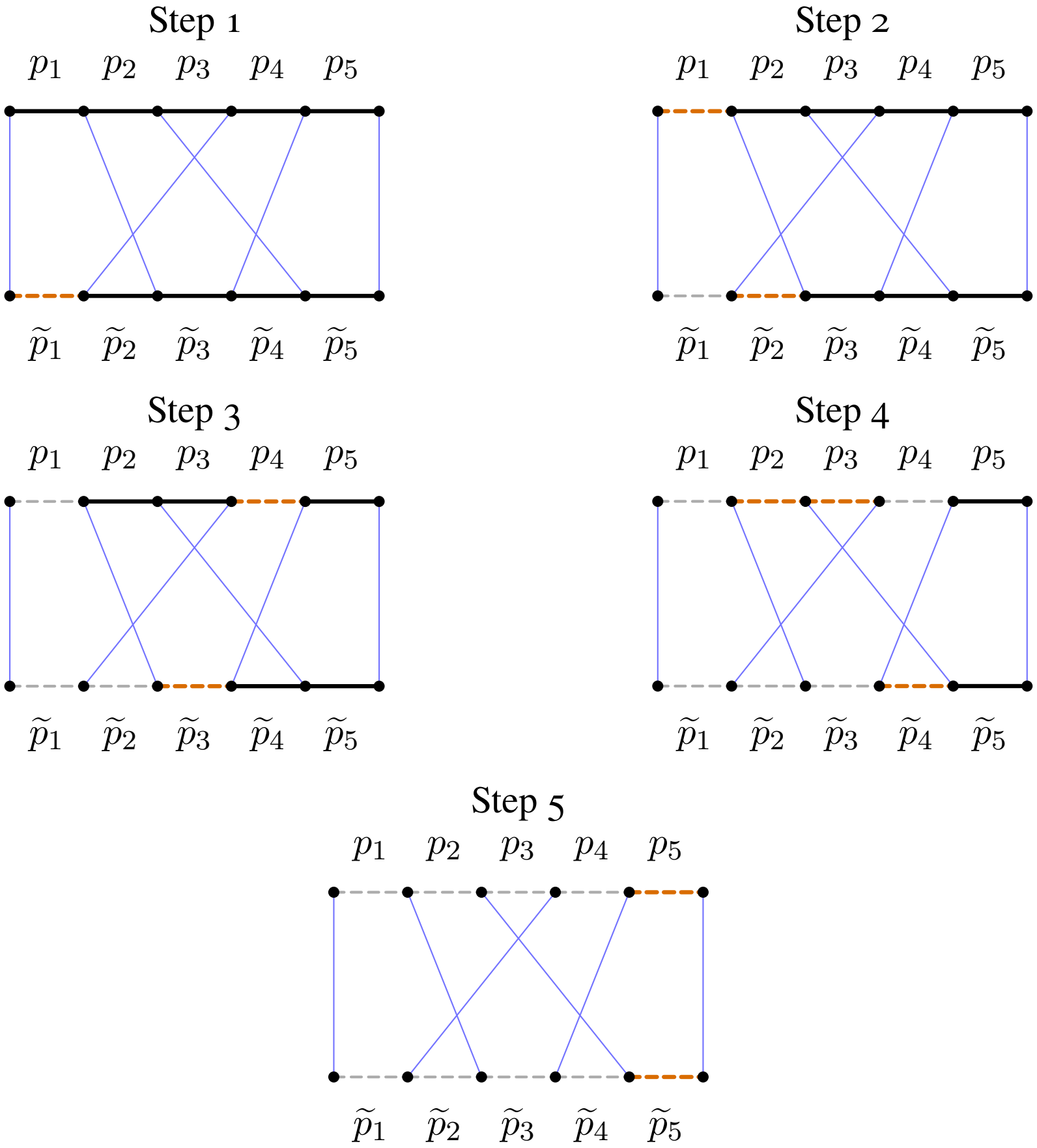

\newpage
We now provide the diagrammatic representation using $G_\sigma$: on the left, the sequence of the successive modified $G_\sigma^{(i)}$ ; on the right, the edges deleted on the left are successively coloured in red.

\begin{minipage}{\linewidth}
\centering
\def\ESYgraph#1#2{%
\pgfmathsetlengthmacro{\ESYx}{\linewidth/6.5}
\begin{tikzpicture}[
    x=\ESYx,y=1.05cm,
    line cap=round,line join=round,
    >={Stealth[length=2.1mm,width=1.45mm]},
    baseline=(current bounding box.center)
]
\foreach \j in {0,...,5}{
    \coordinate (V\j) at (\j,0);
}
\foreach \h in {1,...,5}{
    \pgfmathtruncatemacro{\prevvertex}{\h-1}
    \pgfmathtruncatemacro{\traitee}{(#1>=\h) ? 1 : 0}
    \ifnum#2=0
        \ifnum\traitee=0
            \draw[black,thick] (V\prevvertex)--(V\h);
        \fi
    \else
        \ifnum\traitee=1
            \draw[red!80!black,very thick]
                (V\prevvertex)--(V\h);
        \else
            \draw[black,thick] (V\prevvertex)--(V\h);
        \fi
    \fi
}
\foreach \a/\b/\fin/\num/\arcangle in {
    0/2/2/1/32,
    2/4/4/2/36,
    4/1/4/3/38,
    1/3/3/4/42,
    3/5/5/5/30
}{
    \pgfmathtruncatemacro{\integree}{(#1>=\fin) ? 1 : 0}
    \ifnum#2=0
        \ifnum\integree=0
            \draw[blue!75!black,very thick,->,shorten >=2.4pt]
                (V\a) to[bend left=\arcangle] (V\b);
        \fi
    \else
        \ifnum\integree=1
            \draw[red!80!black,very thick,->,shorten >=2.4pt]
                (V\a) to[bend left=\arcangle] (V\b);
        \else
            \draw[blue!75!black,very thick,->,shorten >=2.4pt]
                (V\a) to[bend left=\arcangle] (V\b);
        \fi
    \fi
}
\foreach \j in {0,...,5}{
    \fill[black] (V\j) circle (2.1pt);
    \node[below=5pt,font=\small] at (V\j) {$v_{\j}$};
}
\path[use as bounding box]
    (-.3,-1.16) rectangle (5.3,1.25);
\end{tikzpicture}%
}

\noindent Step 1: peak\par\smallskip
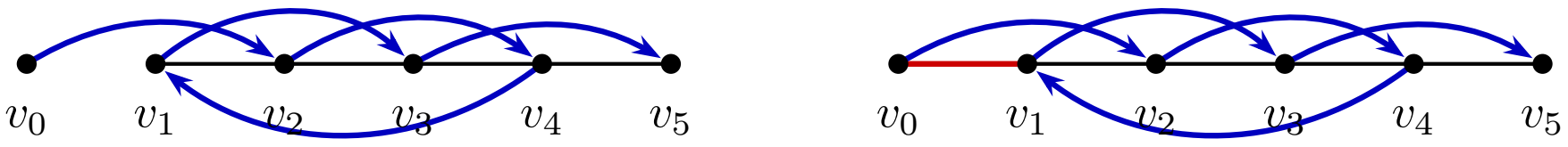
\begin{minipage}[c]{.49\linewidth}
    \centering\ESYgraph{1}{0}
\end{minipage}\hfill
\begin{minipage}[c]{.49\linewidth}
    \centering\ESYgraph{1}{1}
\end{minipage}

\par\vspace{.23cm}
\noindent Step 2: covered slope\par\smallskip
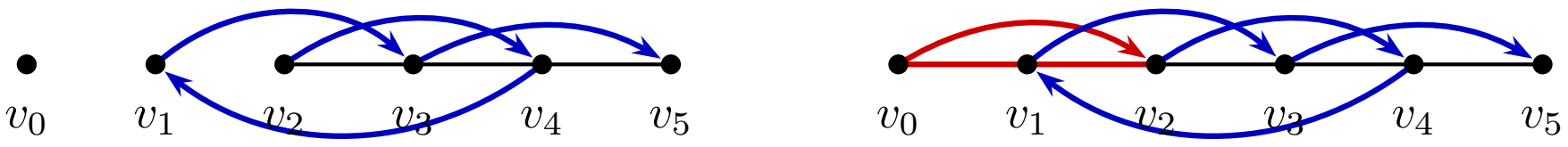
\begin{minipage}[c]{.49\linewidth}
    \centering\ESYgraph{2}{0}
\end{minipage}\hfill
\begin{minipage}[c]{.49\linewidth}
    \centering\ESYgraph{2}{1}
\end{minipage}

\par\vspace{.23cm}
\noindent Step 3: covered slope\par\smallskip
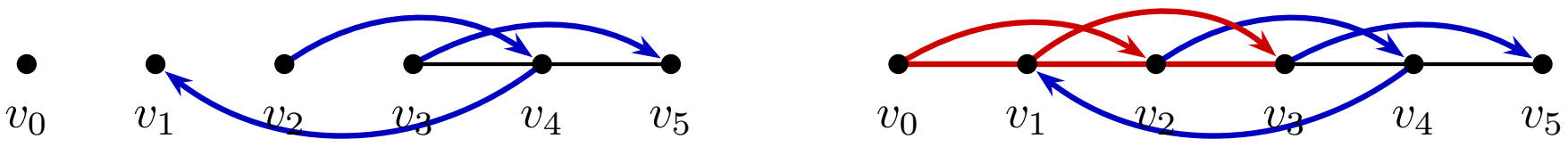
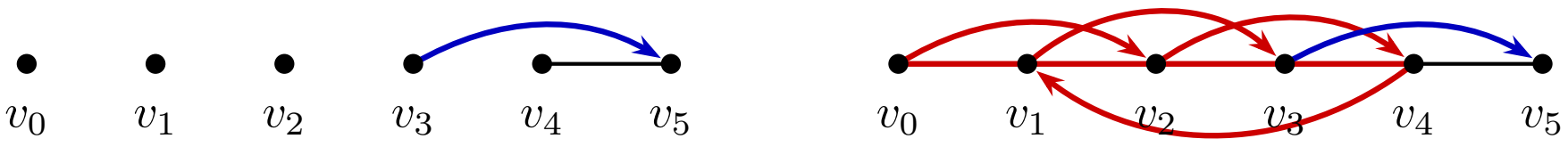
\begin{minipage}[c]{.49\linewidth}
    \centering\ESYgraph{3}{0}
\end{minipage}\hfill
\begin{minipage}[c]{.49\linewidth}
    \centering\ESYgraph{3}{1}
\end{minipage}

\par\vspace{.23cm}
\noindent Step 4: valley\par\smallskip
\begin{minipage}[c]{.49\linewidth}
    \centering\ESYgraph{4}{0}
\end{minipage}\hfill
\begin{minipage}[c]{.49\linewidth}
    \centering\ESYgraph{4}{1}
\end{minipage}

\par\vspace{.23cm}
\noindent Step 5: last integration\par\smallskip
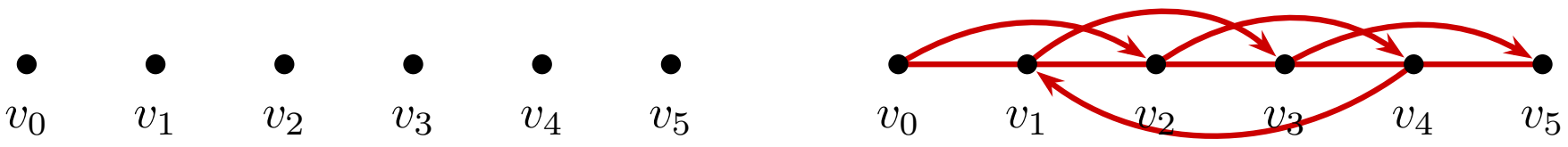
\begin{minipage}[c]{.49\linewidth}
    \centering\ESYgraph{5}{0}
\end{minipage}\hfill
\begin{minipage}[c]{.49\linewidth}
    \centering\ESYgraph{5}{1}
\end{minipage}
\end{minipage}
We observe an interesting phenomenon: steps 2 through 5 are precisely the ones that lead to improved estimates, and they correspond to the detection of cycles in the final representation. This supports the approach outlined in \cite{BC26a}, \cite{BC26b}, which states that the algorithms described in \cite{DHM25}, \cite{DH23} can be understood as Kruskal algorithms, which are cycle-detection algorithms. We can then trace the following lineage of ideas. In \cite{ESY07}, the authors present a non-greedy cutting algorithm, and then, in \cite{LS11}, diagram surgery is based on a Prim-type algorithm  (where the root is chosen arbitrarily); lastly, in \cite{DHM25} and \cite{DH23}, the authors use a greedy algorithm, which is actually a Kruskal-style cycle-detection algorithm (\cite{BC26a}, \cite{BC26b}).

\end{document}